\documentclass{amsart}
\usepackage{amsmath}
\usepackage{amssymb}
\usepackage{url}
\usepackage[mathscr]{eucal}
\usepackage{tikz-cd}
\usepackage[T1]{fontenc}
\usepackage{mathdots}
\usepackage{stmaryrd}
\usepackage{comment}

\usepackage{tikz}
\usetikzlibrary{arrows}

\usepackage{hyperref}
\hypersetup{
    colorlinks,
    citecolor=blue,
    filecolor=blue,
    linkcolor=blue,
    urlcolor=blue
}

\makeatletter
\def\l@subsection{\@tocline{2}{0pt}{2.5pc}{5.5pc}{}}
\makeatother

\newcommand{\hooklongrightarrow}{\lhook\joinrel\longrightarrow}

\newtheorem{theorem}{Theorem}[section]
\newtheorem{corollary}[theorem]{Corollary}
\newtheorem{lemma}[theorem]{Lemma}
\newtheorem{proposition}[theorem]{Proposition}

\theoremstyle{definition}

\newtheorem{remark}[theorem]{Remark}

\DeclareMathOperator{\GSpin}{GSpin}
\DeclareMathOperator{\Spin}{Spin}
\DeclareMathOperator{\SO}{SO}

\DeclareMathOperator{\GL}{GL}
\DeclareMathOperator{\SL}{SL}

\DeclareMathOperator{\Hom}{Hom}

\def\bA{\mathbf A}
\def\bG{\mathbf G}

\def\bD{\mathbf D}
\def\bP{\mathbf P}
\def\bM{\mathbf M}
\def\bU{\mathbf U}
\def\bT{\mathbf T}

\def\R{\mathbb{R}}

\def\Z{\mathbb{Z}}

\def\cO{\mathcal{O}}

\newcommand{\tG}{\widetilde{G}}
\newcommand{\tbG}{\widetilde{\mathbf G}}
\newcommand{\tM}{\widetilde{M}}
\newcommand{\tU}{\widetilde{U}}
\newcommand{\tV}{\widetilde{V}}
\newcommand{\tP}{\widetilde{P}}
\newcommand{\tbM}{\widetilde{\mathbf M}}
\newcommand{\tbU}{\widetilde{\mathbf U}}
\newcommand{\tbP}{\widetilde{\mathbf P}}
\newcommand{\tQ}{\widetilde{Q}}

\newcommand{\tN}{\widetilde{N}}
\newcommand{\tZ}{\widetilde{Z}}
\newcommand{\tbZ}{\widetilde{\mathbf Z}}
\newcommand{\tT}{\widetilde{T}}
\newcommand{\tbT}{\widetilde{\mathbf T}}
\newcommand{\tbB}{\widetilde{\mathbf B}}
\newcommand{\tA}{\widetilde{A}}

\newcommand{\tbA}{\widetilde{\mathbf A}}
\DeclareMathOperator{\Alg}{Alg}
\DeclareMathOperator{\cusp}{cusp}
\DeclareMathOperator{\der}{der}
\DeclareMathOperator{\Gal}{Gal}
\DeclareMathOperator{\Ind}{Ind}
\DeclareMathOperator{\Stab}{Stab}
\newcommand{\cInd}{\operatorname{c\text{-}Ind}}

\newcommand{\nm}[1]{\lvert\cdot\rvert^{#1}}
\newcommand{\num}{\lvert\cdot\rvert}
\DeclareMathOperator{\Jord}{Jord}

\title[The $F$-points of reductive groups]{The $F$-points of reductive groups with simply connected derived subgroups}

\author{Dubravka Ban}
\address{Dubravka Ban, School of Mathematical and Statistical Sciences, 1245 Lincoln Drive, Southern Illinois University, Carbondale, Illinois 62901, U.S.A.}
\email{dban@siu.edu}

\date{\today}

\begin{document}

\begin{abstract}

Let $F$ be a nonarchimedean local field of characteristic zero, and let $\tbG$ be a connected reductive $F$-group whose derived subgroup $\tbG_{\der}$ is simply connected.
In this paper, we study the intermediate subgroups
$\tbG_{\der}(F) \leq H \leq \tbG(F)$
that are closed in $\tbG(F)$.
We establish the structure theory of $H$, including a Bruhat decomposition, and derive corresponding representation-theoretic results, including a version of the Geometrical Lemma.

These subgroups play an important role in understanding the restriction of representations of $\tbG(F)$ to $\tbG_{\der}(F)$.
As an application, we study the restriction of discrete series representations of $\GSpin_{2n+1}(F)$ to $\Spin_{2n+1}(F)$ and give a sufficient condition for the restriction to be multiplicity free.

\end{abstract}

\maketitle


\section{Introduction}

Let $F$ be a nonarchimedean local field of characteristic zero. Let $\tbG$ be a connected reductive group over $F$, and let
\[
    \bG := \tbG_{\der}
\]
denote its derived subgroup. Then $\bG$ is a connected semisimple $F$-group. Throughout the paper, we assume that $\bG$ is simply connected. The quotient $\bD := \tbG/\bG$
is a torus over $F$. We have a short exact sequence of algebraic groups
\begin{equation}\label{eq: seq N general}
    1\longrightarrow\bG\longrightarrow\tbG
    \overset{\nu}{\longrightarrow} \bD\longrightarrow1.
\end{equation}

Passing to the $F$-points $\tG := \tbG(F)$ and $G := \bG(F)$, and using the fact that $\bG$ is simply connected, the short exact sequence \eqref{eq: seq N general} induces a short exact sequence
\begin{equation}\label{eq: seq nu general}
    1\longrightarrow G\longrightarrow\tG 
    \overset{\nu}{\longrightarrow} \bD(F)\longrightarrow 1,
\end{equation}
by Proposition~\ref{prop: F points general}. Here, we use the same symbol $\nu$ for the induced map on $F$-points.

In this paper, we study the intermediate subgroups
\[
    G \leq H \leq \tG
\]
that are closed in \(\tG\). Note that \(H\) is not, in general, the group of \(F\)-points of an algebraic group (Proposition~\ref{prop: H not algebraic}). Thus, the representation theory of \(H\) does not fall within the framework of intermediate groups \(\bG(F) \leq \bG_1(F) \leq \tbG(F)\) studied in \cite{Tadic} and \cite{Chao-Li}.

On the other hand, subgroups \(H\) of finite index carry arithmetic information: when \(\bD\cong\GL_1\), they correspond, via local class field theory, to finite abelian extensions of \(F\) (see Section~\ref{sec: CFT}).

In any case, such a subgroup $H$ is uniquely determined by a closed subgroup $S$ of $\bD(F)$ (Proposition~\ref{prop: H to S bijection}), and we have a short exact sequence
\[
    1\longrightarrow G\longrightarrow H \overset{\nu}{\longrightarrow} S\longrightarrow1.
\]
Moreover, by Theorem~\ref{thm: H general new} (iv), $\nu$ induces an isomorphism of topological groups
\[
    \tG/H\;\xrightarrow{\ \sim\ }\;\bD(F)/S.
\]

\subsection{Restriction of representations from $\tG$ to $G$ --- basic properties}\label{subsec: restriction G}

Denote by $\tZ$ the center of $\tG$. Suppose that $\pi$ is an irreducible admissible representation of $\tG$. Then the restriction $\pi|_G$ decomposes as a finite direct sum of irreducible representations \cite{Silberger-Isogeny, Tadic}. The proof relies on the facts that $\tZ G$ has finite index in $\tG$ and that, by Schur's lemma, the restriction $\sigma|_G$ is irreducible for every irreducible admissible representation $\sigma$ of $\tZ G$.

In Section~\ref{subsec: basic}, we establish some additional properties of the restriction $\pi|_G$ by essentially transferring the proofs for the archetypal example of $\tG=\GL_n(F)$ and $G=\SL_n(F)$ to our general setting. 

The group $\tZ G$ is one of the intermediate subgroups
$G \leq H \leq \tG$.
To apply more advanced representation-theoretic techniques, we need to consider other intermediate subgroups, including both subgroups and supergroups of $\tZ G$. This will be illustrated by our application to  $\GSpin_{2n+1}(F)$ and $\Spin_{2n+1}(F)$.

\subsection{The structure of $H$}

The representation theory of $\tG$ and $G$ is fundamentally
grounded in the structure theory of these groups, and the relevant
structural properties are naturally inherited by the intermediate
subgroups $G \leq H \leq \tG$.

Let $\tbP$ be an $F$-parabolic subgroup of $\tbG$ with Levi
decomposition $\tbP=\tbM\ltimes\tbU$, where $\tbM$ is a Levi
subgroup and $\tbU$ is the unipotent radical of $\tbP$.
Denote by $\tbA\subset\tbM$ the maximal $F$-split torus in the
center of $\tbM$. Define
\[
    P_H := H\cap\tbP(F), \qquad
    M_H := H\cap\tbM(F), \qquad
    A_H := H\cap\tbA(F).
\]
Then $M_H=Z_H(A_H)$ by Proposition~\ref{prop: weyl H},
and $P_H=M_H\ltimes\tU$ by Proposition~\ref{prop: parabolic H}.

In Theorem~\ref{thm: Bruhat H general}, we prove a
general version of the Bruhat decomposition for $H$ with respect
to a pair of standard parabolic subgroups.

\subsection{Representations of $H$}

The structural properties of $H$ and its parabolic subgroups  allow us to apply the general theory of Bernstein and Zelevinsky. For a Levi subgroup $\tbM$ of an $F$-parabolic subgroup $\tbP=\tbM\tbU$ of $\tbG$, with associated parabolic subgroup $P_H=M_H\ltimes\tU$ of $H$ (Proposition~\ref{prop: parabolic H}), the data $(H,M_H,\tU,1)$ satisfies the hypotheses of \cite[1.8]{Bernstein-Zelevinsky}, and we obtain normalized parabolic induction and Jacquet functors
\[
    i_{M_H}^{H}:\Alg{M_H}\longrightarrow\Alg{H}, \qquad r_{M_H}^{H}:\Alg{H}\longrightarrow\Alg{M_H},
\]
defined exactly as for $\tG$ itself. Standard properties of these functors -- exactness, transitivity in stages, and 
Frobenius reciprocity
-- follow directly from \emph{loc. cit.}

The Geometrical Lemma, in its classical form, describes a Jacquet module of a parabolically induced representation of the group of $F$-points of a reductive group in terms of a filtration whose subquotients are given by parabolic induction and Jacquet modules of smaller Levi subgroups (see \cite{Casselman} or \cite[2.12]{Bernstein-Zelevinsky}). This classical form is itself a consequence of a more general result of Bernstein and Zelevinsky, \cite[Theorem 5.2]{Bernstein-Zelevinsky}, which produces such a filtration for a composite $r_{V,\psi}\circ i_{U,\theta}$ of induction and Jacquet modules between arbitrary $l$-groups $\Gamma\supset P=MU$ and $\Gamma\supset Q=NV$, subject to a list of structural hypotheses -- most notably, that $Q$ has finitely many orbits on $P\backslash\Gamma$, and a compatibility (\emph{decomposability}) between the pairs $(M,U)$ and $(N,V)$ along each orbit.

We identify the corresponding data for $H$ 
and verify that it satisfies all of Bernstein--Zelevinsky's hypotheses.
The key point is that the orbits of $Q_H$ on $P_H\backslash H$ are governed by the Bruhat decomposition for $H$ of Section~\ref{subsec: bruhat H}; the remaining hypotheses descend from the corresponding classical facts for $\tG$. This gives the Geometrical Lemma for $H$ (Lemma~\ref{lem: geom lemma H}).

Furthermore, we show that this filtration can be described in its classical form (Theorem~\ref{thm: geom lemma H classical}), directly in terms of the smaller Levi subgroups of $H$ themselves, with no correction twist -- exactly as in the classical case for $\tG$.

\subsection{Multiplicity-free restriction}

As an application, we study the restriction of discrete series representations of $\GSpin_{2n+1}(F)$ to $\Spin_{2n+1}(F)$. We give a sufficient condition for this restriction to be multiplicity free (Theorem~\ref{thm: multipl free}).

For the proof, we start with the sequence \eqref{eq: seq nu general} for these groups: 
\begin{equation}\label{eq: seq nu} 
    1 \longrightarrow \Spin_{2n+1}(F) \longrightarrow \GSpin_{2n+1}(F) \overset{\nu}{\longrightarrow} F^\times \longrightarrow 1. 
\end{equation} 
We consider the subgroup \[ H:= \nu^{-1}((F^\times)^2). \] The group $H$ is the product of $\Spin_{2n+1}(F)$ and the center of $\GSpin_{2n+1}(F)$. Consequently, by the results described in Section~\ref{subsec: restriction G}, the problem of restricting representations of $\GSpin_{2n+1}(F)$ to $\Spin_{2n+1}(F)$ reduces to the problem of restricting them to $H$.

The proof proceeds by induction, using the classification of discrete series representations of $\GSpin_{2n+1}(F)$ due to Kim and Mati\'c \cite{Kim-Matic} (see also \cite{Moe-Tadic}). An important ingredient in the proof is information about Jacquet modules of $\pi$, obtained via the Geometric Lemma. The multiplicity-free property of $\pi|_H$ relies on the fact that a particular term $\tau$ in a Jacquet module of $\pi$ occurs with multiplicity one. Moreover, if $\chi \otimes \tau$ also occurs in this Jacquet module, where $\chi$ is a quadratic character of $\tG$ that is trivial on $H$, then $\chi \otimes \tau \simeq \tau$ (Proposition~\ref{prop: mu star}).

Consequently, the restriction of $\tau$ to the corresponding Levi factor of $H$ occurs with multiplicity one in the Jacquet module of $\pi|_H$. As in the proof of Theorem~\ref{thm: multipl free}, this implies that $\pi|_H$ is multiplicity free.

We also study the finer structure of the restriction. For a supercuspidal representation $\pi$ that is obtained by compact induction, we show that $\pi|_H$, and hence $\pi|_{\Spin_{2n+1}(F)}$ is always reducible. This follows from the property that the group of characters of $\tG$ trivial on $H$ and fixing $\pi$ always contains the unramified quadratic character (Proposition~\ref{prop: restr cusp}).

\subsection{Notation}

Let $F$ be a nonarchimedean local field of characteristic zero, with ring of integers $\cO_F$. Let $q=p^f$ denote the cardinality of the residue field of $F$.

We denote algebraic $F$-groups by boldface letters and their groups of $F$-points by the corresponding letters in ordinary type; for instance, $M=\bM(F)$ or $\tM=\tbM(F)$.

In this paper, $\tbG$ is a connected reductive group over $F$, and
\[
    \bG:=\tbG_{\der}
\]
denotes its derived subgroup. 
Then $\bG$ is a connected semisimple $F$-group. Throughout the paper, we assume that $\bG$ is simply connected.
The quotient
\[
    \bD := \tbG/\bG
\]
is a torus over $F$. We write $\bD(F)$ for its $F$-points, rather than introduce a separate symbol, in order to keep the $F$-rational structure visible throughout.

We denote by $H$ an intermediate subgroup $G \leq H \leq \tG$
that is closed in $\tG$.

In Section~\ref{sec: application}, we specialize to
$\tbG=\GSpin_{m}$ and $\bG=\Spin_{m}$ and assume $p \ne 2$.

\section{Intermediate subgroups $G \leq H \leq \tG$}\label{sec: H general}

Recall from the Notation subsection that $\bG=\tbG_{\der}$ is simply connected.  

In this section, we study the homomorphism $\nu: \tG \to \bD(F)$. We show that it is continuous, open, and surjective (Lemma~\ref{lem: nu open}). Moreover, $\nu$ induces a one-to-one correspondence between the intermediate subgroups $G \leq H \leq \tG$ that are closed in $\tG$ and the closed subgroups $S\leq\bD(F)$ (Proposition~\ref{prop: H to S bijection}). 

We also show that $H$ need not be algebraic: $H$ need not be isomorphic, as an abstract group, to the $F$-points of any  algebraic subgroup of $\tbG$ containing $\bG$.

We start by proving the exact sequence \eqref{eq: seq nu general} from the Introduction.

\begin{proposition}\label{prop: F points general}
The short exact sequence \eqref{eq: seq N general} induces a short exact sequence
\[
    1\longrightarrow G\longrightarrow\tG\overset{\nu}{\longrightarrow}\bD(F)\longrightarrow1.
\]
\end{proposition}

\begin{proof}
Taking $F$-points of \eqref{eq: seq N general}, the long exact sequence in (nonabelian) Galois cohomology associated to \eqref{eq: seq N general} reads
\[
    1\longrightarrow G\longrightarrow\tG\overset{\nu}{\longrightarrow}\bD(F)
    \overset{\delta}{\longrightarrow} H^1(F,\bG)\longrightarrow H^1(F,\tbG),
\]
where $\delta$ is the connecting map. By exactness, it suffices to show that $\delta$ is trivial. For this, it suffices to show that $H^1(F,\bG)=1.$

Since $\bG$ is semisimple and simply connected and $F$ is a nonarchimedean local field, Kneser's theorem \cite{Kneser} gives
\begin{equation}\label{eq: H1=1}
    H^1(F,\bG)=1.   
\end{equation}
Hence $\delta$ is trivial, so $\nu:\tG\to\bD(F)$ is surjective, with kernel $G$ by left exactness. This completes the proof.
\end{proof}

\begin{lemma}\label{lem: nu open}
The map $\nu:\tG\to\bD(F)$ is continuous, open, and surjective.
\end{lemma}

\begin{proof}
The continuity and surjectivity of $\nu$ follow from its definition and Proposition~\ref{prop: F points general}, respectively. It remains to prove that $\nu$ is open.

Since $\tbG$ is smooth, \cite[Cor.~3.7]{Platonov-Rapinchuk} implies that, for every nonempty open subset $U_0\subseteq\tG$, the image $\nu(U_0)$ has nonempty interior in $\bD(F)$. We use this to prove that $\nu$ is open at the identity $e\in\tG$; since $\nu$ is a homomorphism, this then implies that $\nu$ is an open map.

Let $W$ be an open neighbourhood of $e$ in $\tG$. By continuity of the map
\[
        (a,b)\longmapsto ab^{-1}
\]
at $(e,e)$, there exists an open neighbourhood $W'$ of $e$ such that $W'(W')^{-1}\subseteq W.$
By the cited result, $\nu(W')$ has nonempty interior. Thus there exist $w_0\in W'$ and an open neighbourhood $U'$ of $\nu(w_0)$ in $\bD(F)$ such that $U'\subseteq\nu(W').$
Since $\bD(F)$ is a topological group, $U'\nu(w_0)^{-1}$
is an open neighbourhood of the identity in $\bD(F)$. Moreover,
\[
    U'\nu(w_0)^{-1}
    \subseteq \nu(W')\nu(w_0)^{-1}
    \subseteq \nu(W')\nu(W')^{-1}
    =\nu\bigl(W'(W')^{-1}\bigr)
    \subseteq \nu(W).
\]

Hence $\nu(W)$ contains an open neighbourhood of the identity for every open neighbourhood $W$ of $e$. Therefore $\nu$ is open at $e$, and consequently $\nu$ is an open map.
\end{proof}

\subsection{Closed subgroups of $\bD(F)$}

In this subsection, we relate the closed intermediate subgroups 
$G \leq H \leq \tG$ to the closed subgroups of $\bD(F)$.

\begin{theorem}\label{thm: H general new}
For a closed subgroup $S\leq\bD(F)$, define
\begin{equation}\label{eq: H general def}
    H \;=\; H_S \;:=\; \nu^{-1}(S) \;=\; \{\,h\in\tG \mid \nu(h)\in S\,\}.
\end{equation}
Then,
\begin{enumerate}
    \item[(i)] $H$ is a subgroup of $\tG$ containing $G$, and $\nu|_H:H\to S$ is surjective with kernel $G$, giving a short exact sequence
    \[
        1\longrightarrow G\longrightarrow H \overset{\nu}{\longrightarrow} S\longrightarrow1.
    \]
    \item[(ii)] $H$ is closed and normal in $\tG$, and
    \[
        [\tG:H]=[\bD(F):S].
    \]

    \item[(iii)] The quotient $\tG/H$ is a locally compact Hausdorff topological group, and $\nu$ induces an isomorphism of topological groups
    \[
        \tG/H\;\xrightarrow{\ \sim\ }\;\bD(F)/S.
    \]
    
    \item[(iv)] Denote by $X_H$ the group of continuous characters of $\tG$ that are trivial on $H$. Then
    \[
    X_H \;\cong\; \widehat{\bD(F)/S}.
\]
\end{enumerate}
\end{theorem}

\begin{proof}
(i) This is clear, since $H=\nu^{-1}(S)$, $\ker\nu=G$, and $\nu$ is surjective (Proposition~\ref{prop: F points general}).

(ii) Since $\bD(F)$ is abelian, $S\trianglelefteq\bD(F)$. The composite
\[
        \tG \overset{\nu}{\longrightarrow}  \bD(F)\longrightarrow \bD(F)/S
\]
is a continuous homomorphism of topological groups with kernel $H$.
Since $S$ is closed, the quotient $\bD(F)/S$ is Hausdorff, and hence $H$ is closed. As the kernel of a homomorphism, $H$ is also normal in $\tG$.

Moreover, the map
\[
    \overline{\nu}:\tG/H\longrightarrow\bD(F)/S,
    \qquad
    gH\longmapsto \nu(g)S,
\]
is a continuous group homomorphism of topological groups and an isomorphism of abstract groups. It follows that
\[
        [\tG:H]=[\bD(F):S].
\]

(iii) Since $\nu$ is open by Lemma~\ref{lem: nu open}, $\overline{\nu}$ is open. Hence $\overline{\nu}$ is a homeomorphism, and therefore
\[
        \tG/H\xrightarrow{\ \sim\ }\bD(F)/S
\]
is an isomorphism of topological groups.

(iv) Since $H$ is closed and normal in $\tG$ (part (ii)), $\tG/H$ carries the quotient topology, and the projection $p:\tG\to\tG/H$ is a continuous open surjection. A continuous character of $\tG$ trivial on $H$ factors uniquely through $p$ as a continuous character of $\tG/H$. Conversely, precomposing any continuous character of $\tG/H$ with $p$ gives a continuous character of $\tG$ trivial on $H$. This correspondence is a group isomorphism, so
\[
    X_H \;\cong\; \widehat{\tG/H},
\]
the Pontryagin dual of $\tG/H$. By part (iii), $\tG/H\xrightarrow{\sim}\bD(F)/S$ as topological groups, and Pontryagin duality carries isomorphic locally compact abelian groups to isomorphic duals; hence $X_H \;\cong\; \widehat{\bD(F)/S}.$
\end{proof}

\begin{proposition}\label{prop: H to S bijection}
The maps $S\mapsto H_S$ and $H\mapsto\nu(H)$ are mutually inverse bijections between closed subgroups $S\leq\bD(F)$ and closed subgroups $H$ with $G\leq H\leq\tG$.
\end{proposition}

\begin{proof}

Given a closed subgroup $S\leq\bD(F)$: by Theorem~\ref{thm: H general new}(i)--(ii), $H_S=\nu^{-1}(S)$ is a closed subgroup of $\tG$ containing $G$, and $\nu(H_S)=S$, since $\nu|_{H_S}:H_S\to S$ is surjective.

Conversely, let $H$ be a closed subgroup with $G\leq H\leq\tG$, and set $S:=\nu(H)$. Since $G=\ker\nu\subseteq H$, we have $H=\nu^{-1}(\nu(H))=\nu^{-1}(S)$ (a standard fact for subgroups containing the kernel of a homomorphism). As $H$ is closed, $\tG\setminus H=\nu^{-1}(\bD(F)\setminus S)$ is open. Since $\nu$ is continuous, open, and surjective (Lemma~\ref{lem: nu open}), $\bD(F)\setminus S=\nu\bigl(\nu^{-1}(\bD(F)\setminus S)\bigr)$ (using surjectivity) is open, being the image of an open set under the open map $\nu$; hence $S$ is closed. Finally,
\[
    H_S \;=\; \nu^{-1}(S) \;=\; H.
\]
These two constructions are mutually inverse, giving the desired bijection between closed subgroups $S\leq\bD(F)$ and closed subgroups $H$ with $G\leq H\leq\tG$. 
\end{proof}

\subsection{$H$ need not be algebraic}

In this subsection, we show that $H_S$ need not be an algebraic object. More precisely, in Proposition~\ref{prop: H not algebraic}, we give sufficient conditions under which the intermediate group $G\subsetneq H_S\subsetneq\tG$ cannot be realized, even up to abstract group isomorphism, as the group of $F$-points of a proper intermediate algebraic group.

Recall that $G$ is called perfect if $[G,G]=G$. In our setting, $G$ is perfect, for instance, when $\bG$ is split, since $\bG$ is assumed to be simple and simply connected.

\begin{proposition}\label{prop: H not algebraic}
Suppose that $\bD\cong\GL_1$ and that $G=\bG(F)$ is a perfect group. Let $S\leq\bD(F)$ be a closed subgroup of finite index with $S\neq\bD(F)$, so that $G\subsetneq H_S\subsetneq\tG$. Then $H_S$ is not isomorphic, as an abstract group, to $\bG_1(F)$ for any algebraic $F$-subgroup $\bG_1$ with $\bG\leq\bG_1\leq\tbG$ and $\bG\neq\bG_1\neq\tbG$.
\end{proposition}

\begin{proof}
Closed algebraic $F$-subgroups $\bG_1$ of $\tbG$ containing $\bG$ correspond bijectively, via
\[
    \bG_1\longmapsto \bD_1:=\nu(\bG_1),
\]
to closed algebraic $F$-subgroups $\bD_1$ of $\bD$, with
$\bG_1=\nu^{-1}(\bD_1)$.
Since $\bD\cong\GL_1$, every proper nontrivial closed algebraic $F$-subgroup of $\bD$ is $\mu_k$ for some $k\geq2$. Thus, under the hypotheses $\bG\neq\bG_1\neq\tbG$, we have $\bD_1=\mu_k$
for some $k\geq2$.

Taking $F$-points of
\[
    1\longrightarrow\bG\longrightarrow\bG_1\longrightarrow\mu_k\longrightarrow1
\]
and using $H^1(F,\bG)=1$ from equation \eqref{eq: H1=1}, we obtain
\[
    \bG_1(F)/G\cong\mu_k(F).
\]
In particular, $\bG_1(F)/G$ is finite.

Since $\tG/G\cong\bD(F)$ is abelian and $G$ is perfect, for any subgroup
$G\leq K\leq\tG$ we have $[K,K]\subseteq G=[G,G]\subseteq[K,K]$, i.e.\
$[K,K]=G$. Applying this to $K=H_S$ and $K=\bG_1(F)$ gives
\[
    H_S^{\mathrm{ab}}=H_S/G\cong S,
    \qquad
    \bG_1(F)^{\mathrm{ab}}=\bG_1(F)/G \cong \mu_k(F).
\]
Since $S$ has finite index in the infinite group $\bD(F)\cong F^\times$,
$S$ is infinite, whereas $\bG_1(F)^{\mathrm{ab}}$ is finite. Abelianization
is an isomorphism invariant, so $H_S\not\cong\bG_1(F)$.
\end{proof}


\section{Tori}


Let $\tbZ$ denote the center of $\tbG$. Since $F$ is infinite and $\tbG$ is connected, $\tG=\tbG(F)$ is Zariski dense in $\tbG$ (see, e.g., \cite[18.3]{Borel}). We claim that  $Z(\tG)=\tbZ(F)$.
Indeed, the inclusion $\tbZ(F)\subseteq Z(\tG)$ is immediate. Conversely, let $z\in Z(\tG)$. Then the centralizer $C_{\tbG}(z)$ contains the Zariski-dense subgroup $\tG$, and hence $C_{\tbG}(z)=\tbG$. Thus $z\in\tbZ(F)$, proving the claim.

We write
\[
    \tZ:=\tbZ(F)=Z(\tG).
\]

We record the following finiteness statement.

\begin{lemma}\label{lem: isogeny finite index}
Let $f:\bT_1\to \bT_2$ be a central isogeny of $F$-tori, with finite kernel $\mathbf{K}$. Then $f(\bT_1(F))$ has finite index in $\bT_2(F)$, of index, and
\[
    [\bT_2(F):f(\bT_1(F))]\leq|H^1(F,\mathbf K)|.
\]
\end{lemma}

\begin{proof}
The exact sequence $1\to \mathbf{K} \to \bT_1\overset{f}{\to} \bT_2\to1$ gives a long exact sequence in Galois cohomology
\[
    \bT_1(F)\overset{f}{\longrightarrow}\bT_2(F)\overset{\delta}{\longrightarrow}H^1(F,\mathbf{K})\longrightarrow H^1(F,\bT_1).
\]
Thus $f(\bT_1(F))=\ker\delta$, and $\delta$ induces an injection 
\[ 
    \bT_2(F)/f(\bT_1(F)) \hookrightarrow H^1(F,\mathbf{K}). 
\] 
Since $\mathbf{K}$ is a finite $\Gal(\bar F/F)$-module and $F$ is a local field, $H^1(F,\mathbf{K})$ is finite \cite[II.5.2]{Serre-GaloisCohomology}. Hence 
\[ 
    [\bT_2(F):f(\bT_1(F))] \leq |H^1(F,\mathbf{K})|<\infty. 
\]
\end{proof}

\begin{proposition}\label{prop: nu Z finite index}

Let $\tbZ^\circ$ denote the identity component of $\tbZ$.
\begin{enumerate}
    \item[(i)] The restriction $\nu|_{\tbZ^\circ}:\tbZ^\circ\to\bD$ is an isogeny of $F$-tori, and both $\nu(\tbZ^\circ(F))$ and $\nu(\tZ)=\nu(\tbZ(F))$ have finite index in $\bD(F)$.
    \item[(ii)] Both $\nu(\tbZ^\circ(F))$ and $\nu(\tZ)$ are closed in $\bD(F)$.
\end{enumerate}
    
\end{proposition}

\begin{proof}
(i) By Borel's structure theorem \cite[14.2]{Borel},
\[
    \tbG=\bG\cdot\tbZ^\circ
\]
with $\bG\cap\tbZ^\circ$ finite.  Restricting $\nu:\tbG\to\bD$ to $\tbZ^\circ$, and using $\ker\nu=\bG$, we find that $\nu|_{\tbZ^\circ}:\tbZ^\circ\to\bD$ is surjective  with kernel $\bG\cap\tbZ^\circ$. Thus, $\nu|_{\tbZ^\circ}$ is an isogeny of $F$-tori with kernel $\bG\cap\tbZ^\circ$, and
by Lemma~\ref{lem: isogeny finite index}, $\nu(\tbZ^\circ(F))$ has index at most $|H^1(F,\bG\cap\tbZ^\circ)|$ in $\bD(F)$. 
Since $\tbZ^\circ(F)\subseteq\tbZ(F)=\tZ,$
we have 
\[ 
    \nu(\tbZ^\circ(F)) \subseteq \nu(\tZ) \subseteq \bD(F), 
\] 
and a subgroup of $\bD(F)$ containing the finite-index subgroup $\nu(\tbZ^\circ(F))$ is itself of finite index. Hence $\nu(\tZ)$ has finite index in $\bD(F)$.

(ii) Since $\tbZ^\circ(F)$ is $\sigma$-compact, we can write it as 
$\tbZ^\circ(F)=\bigcup_n K_n$ with $K_n$ compact. Then $S:=\nu(\tbZ^\circ(F))$ is also $\sigma$-compact. By (i), $S$ has finite index in $\bD(F)$. Then
\[
    \bD(F)=\bigcup_{i=1}^r d_iS= \bigcup_{i=1}^r \bigcup_{n}d_i\nu(K_n).   
\]
By the Baire category theorem some $d_i\nu(K_n)$ has nonempty interior, so $S$ contains a nonempty open set, and therefore $S$ is open. An open subgroup is closed, proving that $S$ is closed. Finally, as a finite union of closed cosets of $S$, $\nu(\tZ)$ is also closed in $\bD(F)$.
\end{proof}

\begin{corollary}\label{cor: ZG finite index}
Both $\tbZ^\circ(F)\cdot G$ and $\tZ G$ have finite index in $\tG$.
\end{corollary}

\begin{proof}
Let
\[
     S:= \nu(\tbZ^\circ(F)\cdot G) = \nu(\tbZ^\circ(F)).
\]
By Proposition~\ref{prop: nu Z finite index}, $S$ has finite index in $\bD(F)$. Hence, by Theorem~\ref{thm: H general new}(ii), $\tbZ^\circ(F)\cdot G$ has index $[\bD(F):S]$ in $\tG$.
Since $\tZ G \supseteq \tbZ^\circ(F)\cdot G$, it follows that $\tZ G$ also has finite index in $\tG$.
\end{proof}

\subsection{Maximal tori and the equality $\tG=\tT G$}\label{subsec: maximal torus}

Fix a maximal torus $\tbT\subset\tbG$, and set $\bT:=\tbT\cap\bG$, which is a maximal torus of $\bG$.  Since the center is contained in every maximal torus and maximal tori are self-centralizing, we have 
$\tbZ\subseteq C_{\tbG}(\tbT)=\tbT.$
Together with $\tbG=\bG\cdot\tbZ^\circ$, this gives 
\[ 
    \tbG=\bG\cdot\tbT 
\] 
algebraically. By the second isomorphism theorem, the inclusion $\tbT\hookrightarrow\tbG$ therefore induces an isomorphism of $F$-tori
\[
    \tbT/\bT \;\xrightarrow{\ \sim\ }\; \tbT\bG/\bG \;=\; \tbG/\bG \;=\; \bD,
\]
so restricting $\nu$ to $\tbT$ gives a short exact sequence of $F$-tori
\begin{equation}\label{eq: T tT D}
    1\longrightarrow \bT\longrightarrow\tbT\overset{\nu|_{\tbT}}{\longrightarrow}\bD\longrightarrow1.
\end{equation}

\begin{proposition}\label{prop: tT surjective}

Let $\tT:=\tbT(F)$.

\begin{enumerate}
    \item[(i)] $\nu(\tT)$ has finite index in $\bD(F)$.
    \item[(ii)] If $ H^1(F,\bT)=1$, then $\nu(\tT)=\bD(F)$, and consequently $\tG \;=\; \tT\cdot G.$
  
\end{enumerate}

\end{proposition}

\begin{proof}

(i) Since $\tbZ\subseteq\tbT$, we have
$\tZ=\tbZ(F)\subseteq\tbT(F)=\tT$,
and hence 
\[ 
    \nu(\tZ)\subseteq\nu(\tT)\subseteq\bD(F). 
\] 
By Proposition~\ref{prop: nu Z finite index}, $\nu(\tZ)$ has finite index in $\bD(F)$. Therefore $\nu(\tT)$ also has finite index in $\bD(F)$.

(ii)  Taking $F$-points of \eqref{eq: T tT D} gives the exact sequence
\[
    \tT \longrightarrow \bD(F) \overset{\delta}{\longrightarrow} H^1(F,\bT),
\]
so $\nu(\tT)=\ker\delta$.
If $H^1(F,\bT)=1$, then $\delta$ has trivial target, so $\ker\delta=\bD(F)$. Hence $\nu(\tT)=\bD(F).$
Since $\ker\nu=G$ and $\nu(\tT)=\bD(F)=\nu(\tG),$  we obtain 
$\tT\cdot G =\nu^{-1}(\nu(\tT)) =\nu^{-1}(\bD(F)) =\tG.$
\end{proof}

\begin{corollary}[Split maximal torus]\label{cor: tT split} 

If $\tbT$ is an $F$-split torus, then  $\tG=\tT\cdot G.$ 
\end{corollary}

\begin{proof} Since $\bT\subseteq\tbT$ is a subtorus of a split torus, $\bT$ is split. Hence $\bT\cong\GL_1^r$
for some $r$, and therefore \[ H^1(F,\bT) \cong H^1(F,\GL_1)^r =1 \] by Hilbert's Theorem 90. The result now follows from Proposition~\ref{prop: tT surjective}(ii). \end{proof}


\section{Local class field theory and the subgroups $S\leq\bD(F)$}
\label{sec: CFT}

Among the intermediate subgroups $G \leq H \leq \tG$, those of finite index in $\tG$ are particularly important for applications. By Proposition~\ref{prop: H to S bijection}, they correspond to subgroups $S\leq\bD(F)$ of finite index in $\bD(F)$.

\subsection{The case $\bD\cong\GL_1$}\label{subsec: CFT GL1}

Suppose that $\bD\cong\GL_1$ (as is the case, for example, when $\tbG=\GSpin_m$ or $\tbG=\GL_n$), so that $\bD(F)=F^\times$. A closed subgroup of finite index in a topological group is open, since its complement is a finite union of closed cosets. Conversely, every open subgroup is closed. Hence, the open and closed subgroups of finite index in $F^\times$ coincide.

\begin{theorem}[Local Class Field Theory]\label{thm: LCFT}
For every finite abelian extension $E/F$, the local reciprocity map induces an
isomorphism
\[
    \operatorname{rec}_{E/F}:F^\times/N_{E/F}(E^\times)\xrightarrow{\;\sim\;}\Gal(E/F).
\]
Moreover (Existence Theorem), every open subgroup of finite index in $F^\times$
is of the form $N_{E/F}(E^\times)$ for a unique finite abelian extension $E/F$.
Hence, $E\mapsto N_{E/F}(E^\times)$ is an inclusion-reversing bijection between
finite abelian extensions of $F$ and open subgroups of finite index in $F^\times$.
\end{theorem}

\begin{corollary}\label{cor: H extension}
The map
\[
    E\mapsto H_S, \quad S=N_{E/F}(E^\times),
\]
is a bijection between finite
abelian extensions $E/F$ and closed subgroups $H$ with $G\le H\le\tG$ and
$[\tG:H]<\infty$. Each $H_S$ is normal in $\tG$, and
\[
    \tG/H_S\;\cong\;F^\times/S\;\cong\;\Gal(E/F);
\]
in particular $[\tG:H_S]=[E:F]$.
\end{corollary}

\begin{proof}
By Theorem~\ref{thm: LCFT}, $E\mapsto S:=N_{E/F}(E^\times)$ is a bijection between finite abelian extensions $E/F$ and open finite-index subgroups of $F^\times$; as noted above, this is the same as the closed finite-index subgroups $S\leq\bD(F)$. By Proposition~\ref{prop: H to S bijection}, $S\mapsto H_S$ is a bijection between closed subgroups $S\leq\bD(F)$ and closed subgroups $H$ with $G\leq H\leq\tG$, with inverse $H\mapsto\nu(H)$; since $[\tG:H_S]=[\bD(F):S]$ by Theorem~\ref{thm: H general new}(ii), this restricts to a bijection between the closed finite-index $S$'s and closed finite-index $H$'s. Composing gives the stated bijection $E\mapsto H_S$. Finally, $\tG/H_S\cong\bD(F)/S=F^\times/S$ by Theorem~\ref{thm: H general new}(iii), and $F^\times/S\cong\Gal(E/F)$ by Theorem~\ref{thm: LCFT}.
\end{proof}


\section{The structure of $H$}\label{sec: structure H}

In this section, $H=\nu^{-1}(S)$ for a closed subgroup $S\leq\bD(F)$.
We define parabolic subgroups, Levi subgroups and relative Weyl groups of $H$, and prove their basic properties. In addition, we prove the Bruhat decomposition for $H$.

\subsection{Parabolic subgroups of $G$}
\label{subsec: parabolic G}

Fix an $F$-parabolic subgroup $\tbP\subseteq\tbG$ and an $F$-defined Levi factor $\tbM$, so that
\[
    \tbP=\tbM\ltimes\tbU,
\]
where $\tbU=R_u(\tbP)$ is the unipotent radical of $\tbP$. Let $\tbA$ denote the maximal $F$-split torus in the center of $\tbM$. Recall that $\tbM=Z_{\tbG}(\tbA)$, the centralizer of $\tbA$ in $\tbG$. Set
\[
    \bM:=\tbM\cap\bG,
    \quad
    \bP:=\tbP\cap\bG, \quad \bA:=\tbA\cap\bG.
\]
Then  $\tbU\subseteq\bG$ and
\begin{equation}\label{eq: P=BU}
    \bP=\bM\ltimes\tbU
\end{equation}
is an $F$-parabolic subgroup of $\bG$, with unipotent radical $\tbU$ and Levi factor $\bM$. 
These are standard structural properties of a connected reductive algebraic group and its derived subgroup.

\begin{lemma}\label{lem: Levi decomp F points}
Let
\[
    \tP:=\tbP(F),\quad \tM:=\tbM(F),\quad
    \tU:=\tbU(F),\quad \tA:=\tbA(F).
\]
and
\[
    P:=\bP(F),\quad M:=\bM(F),\quad A:=\bA(F)=\tA\cap G.
\]
Then,
\begin{enumerate}
    \item[(i)] $\tP=\tM\ltimes\tU$, and the multiplication map
    $\tM\times\tU\to\tP$ is a homeomorphism.
    
    \item[(ii)] The subgroups $\tM$, $\tU$, and $\tP$ are closed in $\tG$.
    
    \item[(iii)] $\tM=Z_{\tG}(\tA)$.
    
    \item[(iv)] $\tU\subseteq G$, $M=\tM\cap G$, and $ P=\tP\cap G=M\ltimes\tU.$
\end{enumerate}
\end{lemma}

\begin{proof}
    These statements follow from the corresponding facts for algebraic groups recalled above by passing to $F$-points: the $F$-points of closed $F$-subgroups are closed in the analytic topology, an isomorphism of $F$-varieties $\tbM\times\tbU\to\tbP$ induces a homeomorphism on $F$-points, and since $\tbA$ is $F$-split, $\tA$ is Zariski-dense in $\tbA$, so that $Z_{\tG}(\tA)=Z_{\tbG}(\tbA)(F)=\tM$ (see \cite[\S\S 20--21]{Borel}, \cite[\S 4]{Borel-Tits}).
\end{proof}

\begin{proposition}[{\cite[Prop.~3.2.3]{Chao-Li}}]\label{prop: Levi full quotient}
The inclusion map $\tM \hookrightarrow \tG$
induces an isomorphism between locally compact abelian groups:
\[
    \tM/M\xrightarrow{\ \sim\ }\tG/G.
\] 
\end{proposition}

\begin{proof}
  This is the special case $G^\sharp=\bG$ of \cite[Prop.~3.2.3]{Chao-Li}, since $\bG=\tbG_{\der}$ by definition.  
\end{proof}

\begin{lemma}\label{lem: nu M open}
The map $\nu|_{\tM}:\tM\to\bD(F)$ is continuous, open, and surjective, with kernel $M$. Equivalently, $\tG=\tM G$.
\end{lemma}

\begin{proof}
By Lemma~\ref{lem: nu open} and Proposition~\ref{prop: F points general}, $\nu:\tG\to\bD(F)$ is continuous, open, and surjective, with kernel $G$; hence it induces a homeomorphism
\[
    \bar\nu:\tG/G\xrightarrow{\ \sim\ }\bD(F).
\]
By Proposition~\ref{prop: Levi full quotient}, the inclusion $\tM\hookrightarrow\tG$ induces an isomorphism of locally compact abelian groups $\tM/M\xrightarrow{\sim}\tG/G$. Composing this isomorphism with $\bar\nu$ gives a homeomorphism
\[
    \tM/M\xrightarrow{\ \sim\ }\bD(F), \qquad mM\longmapsto\nu(m),
\]
where the displayed formula holds because the isomorphism $\tM/M\to\tG/G$ is induced by the inclusion $\tM\hookrightarrow\tG$. This composite is precisely the map induced by $\nu|_{\tM}$ on the quotient $\tM/M$: indeed $M=\tM\cap G=\ker(\nu|_{\tM})$ by Lemma~\ref{lem: Levi decomp F points}(iv). Hence $\nu|_{\tM}$ is continuous (as the composite of the quotient map $\tM\to\tM/M$, which is continuous and open, with the homeomorphism above), open, and surjective, with kernel $M$.
\end{proof}

\begin{remark}[Levi subgroups of $\tbG$]\label{rem: levi}

Let $\tbM$ be an $F$-Levi subgroup of $\tbG$. Then $\tbM$ is connected and reductive, and its derived subgroup $\tbM_{\der}$ is simply connected. Thus, $\tbM$ satisfies the same hypotheses as $\tbG$, so any result proved for $\tbG$ also applies to $\tbM$. In particular, applying the short exact sequence \eqref{eq: seq nu general} to $\tbM$, we obtain
\begin{equation}\label{eq: ex seq M orig}
    1\longrightarrow \tbM_{\der}(F) \longrightarrow \tM \longrightarrow (\tbM/\tbM_{\der})(F) \longrightarrow 1.
\end{equation}
In general, $\tbM_{\der}(F) \ne M = \tM \cap G$.
On the other hand, by Lemma~\ref{lem: nu M open}, we have the short exact sequence
\begin{equation}\label{eq: ex seq M}
    1 \longrightarrow M \longrightarrow \tM  
    \longrightarrow \bD(F) \longrightarrow 1,   
\end{equation}
where $\bD(F) = \tG/G \cong \tM/M$.

\end{remark}

\subsection{Parabolic subgroups of $H$}\label{subsec: parabolic H}

Recall that $H=\nu^{-1}(S)$ for a closed subgroup $S\leq\bD(F)$.
In this subsection, we define parabolic subgroups of $H$. 
To prove that they decompose as semidirect products of  Levi factors and unipotent radical, we will use the following lemma:

\begin{lemma}[Dedekind's modular law]
\label{lem: modular law}
Let $\Gamma$ be a group and let $A,B,C\leq\Gamma$ be subgroups with
$A\subseteq B$. Then, as subsets of $\Gamma$,
\[
    B\cap(AC)=A(B\cap C)
    \qquad\text{and}\qquad
    B\cap(CA)=(B\cap C)A.
\]
\end{lemma}

\begin{proof}
We first prove the left-hand identity. Since $A\subseteq B$, we have
$A(B\cap C)\subseteq AB=B$, and clearly $A(B\cap C)\subseteq AC$; hence
\[
    A(B\cap C)\subseteq B\cap(AC).
\]
Conversely, let $x\in B\cap(AC)$ and write $x=ac$ with $a\in A$ and
$c\in C$. Since $a\in A\subseteq B$ and $x\in B$, we have
$c=a^{-1}x\in B$. Thus $c\in B\cap C$, and hence
$x=ac\in A(B\cap C)$.

The right-hand identity follows by taking the inverses.
\end{proof}

Fix an $F$-parabolic subgroup $\tbP=\tbM\tbU$ of $\tbG$ and use the notation $\bM$, $M$, $\tM$, $\tU$, $\tP$ of Section~\ref{subsec: parabolic G}. By Lemma~\ref{lem: Levi decomp F points}(iv), $\tU\subseteq G$, so
\begin{equation}\label{eq: N in H}
    \tU \subseteq G \subseteq H.
\end{equation}

Assertions (iii) and (iv) in the following proposition are analogous to the corresponding statements in Theorem~\ref{thm: H general new}. However, that theorem does not apply directly, since the proofs of (iii) and (iv) rely on the exact sequence \eqref{eq: ex seq M}, rather than on \eqref{eq: ex seq M orig} (see Remark~\ref{rem: levi}).

\begin{proposition}\label{prop: parabolic H}
Let $S$ be a closed subgroup of $\bD(F)$ and $H=H_S= \nu^{-1}(S)$. Let $\tbP=\tbM\tbU$ be an $F$-parabolic subgroup of $\tbG$. Define
\[
    P_H := H\cap\tbP(F), \qquad M_H:=H\cap\tbM(F).
\]
Then:
\begin{enumerate}
    \item[(i)] $P_H = M_H\ltimes\tU$: that is, $M_H$ normalizes $\tU$, $M_H\cap\tU=\{1\}$, and $P_H=M_H\tU$.
    \item[(ii)] $M_H = \{m\in\tM \mid \nu(m)\in S\} = (\nu|_{\tM})^{-1}(S)$, and $M\subseteq M_H\subseteq\tM$.
    \item[(iii)] $\nu|_{M_H}:M_H\to S$ is surjective with kernel $M$, giving a short exact sequence
    \[
        1\longrightarrow M\longrightarrow M_H\longrightarrow S\longrightarrow1.
    \]
    \item[(iv)] $M_H$ and $P_H$ are closed normal subgroups of $\tM$ and $\tP$ respectively, and
    \[
        [\tM:M_H] \;=\; [\bD(F):S].
    \]
\end{enumerate}

We call $P_H$ the \emph{parabolic subgroup of $H$ associated to $\tbP$}, with \emph{Levi factor} $M_H$ and \emph{unipotent radical} $\tU$.

\end{proposition}

\begin{proof}
(i) Lemma~\ref{lem: modular law}, applied with $\Gamma=\tG$, $B=H$, $A=\tU$ (using $\tU\subseteq H$ from \eqref{eq: N in H}), and $C=\tM$, gives
\[
    H\cap(\tM\tU) \;=\; (H\cap\tM)\tU \;=\; M_H\tU.
\]
Hence, $P_H=H\cap\tP=M_H\tU$. Since $\tM$ normalizes $\tU$, so does $M_H\subseteq\tM$.  Finally, 
$M_H\cap\tU \subseteq \tM\cap\tU=\{1\}$, and therefore $P_H=M_H\ltimes\tU$.

(ii) By definition $H=\nu^{-1}(S)$, so
\[
    M_H=H\cap\tM=\{m\in\tM\mid\nu(m)\in S\} =(\nu|_{\tM})^{-1}(S).
\]
Since $\nu(M)=\nu(\tM\cap G)=1\in S$ (as $M \subseteq G=\ker\nu$), we get $M\subseteq M_H$; and $M_H\subseteq \tM$ by definition.

(iii) By Lemma~\ref{lem: nu M open}, $\nu(\tM)=\bD(F)$. Then
\[
    \nu(M_H)=S\cap\nu(\tM)=S\cap\bD(F)=S,
\]
so $\nu|_{M_H}:M_H\to S$ is surjective. Its kernel is
\[
    M_H\cap\ker\nu \;=\; M_H\cap G \;=\; (H\cap\tM)\cap G \;=\; \tM\cap(H\cap G) \;=\; \tM\cap G \;=\; M.
\]
This gives the stated short exact sequence.

(iv) By Lemma~\ref{lem: nu M open}, $\nu|_{\tM}$ is continuous, open, and surjective onto $\bD(F)$ -- the same three properties Lemma~\ref{lem: nu open} establishes for $\nu$ itself. Then $M_H$ and $P_H$ are normal and closed in $\tM$ and $\tP$, respectively, being the kernels of the maps $\tM\to\bD(F)/S$ and $\tP\to\bD(F)/S$ induced by $\nu$ (recall that $\nu(\tU)=1$). The index formula 
\[
    [\tM:M_H]=[\bD(F):S]
\]
follows from the coset bijection $m M_H\mapsto\nu(m)S$ between $\tM/M_H$ and $\bD(F)/S$, using surjectivity of $\nu|_{\tM}$ onto $\bD(F)$, exactly as in the proof of Theorem~\ref{thm: H general new}(ii).
\end{proof}

Recall that $\tZ=Z(\tG)$.

\begin{corollary}\label{cor: H cap M is ZM}
For every Levi subgroup $\tbM$ of an $F$-parabolic subgroup of $\tbG$,
\[
    \tZ G \cap \tM = \tZ M.
\]

\end{corollary}

\begin{proof} 
Let $S=\nu(\tZ)$. Then $H=H_S=\tZ G$, as in Corollary~\ref{cor: ZG finite index}.
By Proposition~\ref{prop: parabolic H}, 
$M_H= \tZ G \cap \tM = (\nu|_{\tM})^{-1}(S) = \tZ M.$
\end{proof}

\subsection{Relative Weyl groups of $H$}\label{subsec: weyl H}

With $\tbA$, $\tA$, $\bA$, $A$ as in Section~\ref{subsec: parabolic G}, put
\[
    A_H \;:=\; \tA\cap H .
\]

Let $\tbZ_d$ denote the maximal $F$-split subtorus of $\tbZ^\circ$, where $\tbZ$ is the center of $\tbG$.

\begin{lemma}\label{lem: A decomposition}
The identity component $\bA^\circ$ is an $F$-split torus, and $\tbA=\tbZ_d\cdot\bA^\circ$. Moreover, $\bA^\circ(F)\subseteq A\subseteq A_H$, and $\bA^\circ(F)$ is Zariski-dense in $\bA^\circ$. Consequently, the Zariski closure $\overline{A_H}$ of $A_H$ in $\tbG$ satisfies
\[
    \bA^\circ\;\subseteq\;\overline{A_H}\;\subseteq\;\tbA .
\]
\end{lemma}

\begin{proof}
Since $\bA=\ker(\nu|_{\tbA})$ is a closed subgroup of the split torus $\tbA$, its identity component $\bA^\circ$ is a subtorus of $\tbA$, hence split. Since $\tbZ\subseteq\tbM$ is central in $\tbM$, the torus $\tbZ_d\tbA$ is an $F$-split torus in the center of $\tbM$ containing $\tbA$; by maximality, $\tbZ_d\subseteq\tbA$.

By Proposition~\ref{prop: nu Z finite index}, $\nu|_{\tbZ^\circ}:\tbZ^\circ\to\bD$ is an isogeny. In particular $\nu|_{\tbZ_d}$ has finite kernel, so $\nu(\tbZ_d)$ is an $F$-split subtorus of $\bD$ of dimension $\dim\tbZ_d=\operatorname{rk}_F\tbZ^\circ=\operatorname{rk}_F\bD$. Hence $\nu(\tbZ_d)=\bD_d$, the maximal $F$-split subtorus of $\bD$. As $\nu(\tbA)$ is an $F$-split subtorus of $\bD$, we have $\nu(\tbA)\subseteq\bD_d=\nu(\tbZ_d)$. Thus for every $a\in\tbA(\bar F)$ there is $z\in\tbZ_d(\bar F)$ with $\nu(a)=\nu(z)$, i.e.\ $az^{-1}\in\tbA\cap\ker\nu=\bA$, so $\tbA=\tbZ_d\bA$. Since $[\bA:\bA^\circ]<\infty$, the closed connected subgroup $\tbZ_d\bA^\circ$ has finite index in the connected group $\tbA$, so $\tbA=\tbZ_d\bA^\circ$.

Finally, $\bA^\circ(F)\subseteq\bA(F)=A=\tA\cap G\subseteq\tA\cap H=A_H$, since $G\subseteq H$. As $\bA^\circ$ is $F$-split and $F$ is infinite, $\bA^\circ(F)$ is Zariski-dense in $\bA^\circ$, so $\bA^\circ=\overline{\bA^\circ(F)}\subseteq\overline{A_H}$. The inclusion $\overline{A_H}\subseteq\tbA$ holds because $A_H\subseteq\tA$ and $\tbA$ is Zariski-closed.
\end{proof}

\begin{lemma}\label{lem: NH cap}
$N_H(A_H) = N_{\tG}(\tA)\cap H$.
\end{lemma}

\begin{proof}
($\supseteq$) Let $w\in N_{\tG}(\tA)\cap H$. As $H\trianglelefteq\tG$, $wHw^{-1}=H$, so $w(\tA\cap H)w^{-1}=(w\tA w^{-1})\cap(wHw^{-1})=\tA\cap H$, i.e.\ $w\in N_H(A_H)$.

($\subseteq$) Let $h\in N_H(A_H)$. Conjugation by $h$ is a Zariski-continuous automorphism of $\tbG$ preserving $A_H$, hence $\overline{A_H}$. By Lemma~\ref{lem: A decomposition},
\[
    h\bA^\circ h^{-1}\;\subseteq\; h\,\overline{A_H}\,h^{-1}=\overline{A_H}\;\subseteq\;\tbA .
\]
Also $h\bA^\circ h^{-1}\subseteq h\bG h^{-1}=\bG$, because $\bG$ is normal in $\tbG$. Hence $h\bA^\circ h^{-1}$ is a connected subgroup of $\tbA\cap\bG=\bA$, so it lies in $\bA^\circ$; having the same dimension as $\bA^\circ$, it equals $\bA^\circ$. Since $\tbZ_d$ is central in $\tbG$, Lemma~\ref{lem: A decomposition} gives
\[
    h\tbA h^{-1}=\tbZ_d\cdot h\bA^\circ h^{-1}=\tbZ_d\bA^\circ=\tbA,
\]
so $h\tA h^{-1}=(h\tbA h^{-1})(F)=\tA$, i.e.\ $h\in N_{\tG}(\tA)\cap H$.
\end{proof}

\begin{proposition}\label{prop: weyl H}

With notation as in Proposition~\ref{prop: parabolic H},
define 
\[
    W(M_H) \;:=\; N_H(A_H)/Z_H(A_H) .
\]
Then,
\begin{enumerate}
    \item[(i)] $M_H = Z_H(A_H)$ and $W(M_H)=N_H(A_H)/M_H$.
    \item[(ii)]    The inclusions $N_G(A) \subseteq N_H(A_H) \subseteq N_{\tG}(\tA)$ induce canonical isomorphisms
\[
     W(M)  \;\xrightarrow{\ \sim\ }\;   W(M_H) \;\xrightarrow{\ \sim\ }\; W(\tM).
\]
    \item[(iii)] Every element of $W(\tM)$ has a representative in $N_G(A) \subseteq N_H(A_H)$.
\end{enumerate}

\end{proposition}

\begin{proof}
(i) By Lemma~\ref{lem: Levi decomp F points}(iii), we have
$\tM=Z_{\tG}(\tA)$.
Since $A_H\subseteq\tA$, we obtain
\[
    M_H=\tM\cap H
    =Z_{\tG}(\tA)\cap H
    \subseteq Z_{\tG}(A_H)\cap H
    =Z_H(A_H).
\]
Conversely, let $h\in Z_H(A_H)$. Then $h$ centralizes
$\overline{A_H}\supseteq\bA^\circ$ (Lemma~\ref{lem: A decomposition}), and also centralizes the central torus
$\tbZ_d$. Hence $h$ centralizes $\tbZ_d\bA^\circ=\tbA$, so
\[
    h\in Z_{\tbG}(\tbA)(F)\cap H
    =\tM\cap H=M_H.
\]

(ii)-(iii) By Lemma~\ref{lem: NH cap}, we have $N_H(A_H)=N_{\tG}(\tA)\cap H.$
The same equality holds with $H$ replaced by $G$. Thus
\[
    N_G(A)=N_{\tG}(\tA)\cap G
    \subseteq N_{\tG}(\tA)\cap H
    =N_H(A_H)
    \subseteq N_{\tG}(\tA).
\]

Consider the homomorphism
\[
    \phi_H:\ N_{\tG}(\tA)\cap H \hookrightarrow N_{\tG}(\tA)
    \twoheadrightarrow W(\tM) =N_{\tG}(\tA)/Z_{\tG}(\tA).
\]
Its kernel is $Z_{\tG}(\tA)\cap H =\tM\cap H=M_H.$

We next show that $\phi_H$ is surjective. Let
$\bar w\in W(\tM)$, and choose a representative
$w_0\in N_{\tG}(\tA)$. By Lemma~\ref{lem: nu M open}, there exists $m\in\tM$ such that $\nu(m)=\nu(w_0)^{-1}.$
Then $w_0m\in\ker\nu=G\subseteq H$. Since
\[
    m \in \tM = Z_{\tG}(\tA) \subset N_{\tG}(\tA),
\]
we have $w_0m \in N_{\tG}(\tA)$ and $w_0m\tM=w_0\tM=\bar w.$ 
Thus $w_0m \in N_{\tG}(\tA)\cap G=N_G(A)$, proving (iii). Also, $\phi_H(w_0m)= \bar w$, showing that $\phi_H$ is surjective.

By the first isomorphism theorem, we obtain
\[
    W(M_H)=N_H(A_H)/M_H
    \xrightarrow{\ \sim\ } W(\tM).
\]
The same argument, with $H$ replaced by $G$, gives
\[
    W(M)=N_G(A)/M
    \xrightarrow{\ \sim\ } W(\tM).
\]
Since these isomorphisms are induced by the natural inclusions into
$N_{\tG}(\tA)$, the resulting isomorphism
$W(M)\xrightarrow{\sim}W(M_H)$ is canonical.
\end{proof}

\subsection{The Bruhat decomposition for $H$}\label{subsec: bruhat H}

Fix a maximal \(F\)-split torus \(\tbT_d\) in \(\tbG\).
Let \(\Phi_F=\Phi(\tbG,\tbT_d)\) denote the relative root system of \(\tbG\) with respect to \(\tbT_d\). 
Fix a minimal parabolic subgroup $\tbP_\emptyset$
containing $\tbT_d$, and let
$\Delta\subset\Phi_F$ be the resulting set of simple roots. For $\Theta\subseteq\Delta$, let $\tbP_\Theta\supseteq\tbP_\emptyset$ be the corresponding standard parabolic subgroup, with Levi factor 
$\tbM_\Theta\supseteq\tbM_\emptyset$ and unipotent radical $\tbU_\Theta$. We denote by $\tbA_\Theta$ the maximal $F$-split torus in the center of $\tbM_\Theta$. In particular, 
$\tbA_\emptyset=\tbT_d$.

Let
\[
    W \;:=\; W(\tM_\emptyset) \;=\; N_{\tG}(\tA_\emptyset)/\tM_\emptyset
\]
be the relative Weyl group defined in Section~\ref{subsec: weyl H}, specialized to \(\tM_\emptyset\). By Proposition~\ref{prop: weyl H}, we can identify \(W\) with \(W(M_{\emptyset,H})\).

Let \(W_\Theta\leq W\) denote the Weyl group of the Levi factor \(\tbM_\Theta\). Thus, \(W_\emptyset=\{1\}\) and \(W_\Delta=W\).

\begin{theorem}[Bruhat decomposition for $H$]\label{thm: Bruhat H general}

For $\Theta,\Omega\subseteq\Delta$, let $P_{\Theta,H}=\tP_\Theta\cap H$ and
$P_{\Omega,H}=\tP_\Omega\cap H$.
Every element $w\in W$ has a representative
$\dot w\in N_H(A_{\emptyset,H})$.
The double coset
$P_{\Theta,H}\dot wP_{\Omega,H}$ depends only on
the double coset $W_\Theta w W_\Omega$, and not on the choice of
representative $\dot w$.
Moreover, $H$ admits the following finite disjoint decomposition:
\[
    H=\bigsqcup_{w\in W_\Theta\backslash W/W_\Omega}
    P_{\Theta,H}\,\dot w\,P_{\Omega,H}.
\]
Equivalently, the map
\[
     w\longmapsto P_{\Theta,H}\dot wP_{\Omega,H}
\]
induces a bijection
\[
    W_\Theta\backslash W/W_\Omega
    \overset{\sim}{\longrightarrow}
    P_{\Theta,H}\backslash H/P_{\Omega,H}.
\]
\end{theorem}

\begin{proof}
Existence of representatives in $H$ follows from Proposition~\ref{prop: weyl H}.

By the Bruhat decomposition for $\tG$ (\cite[\S 21.16]{Borel}),
\[
    \tG=\bigsqcup_{w\in W_\Theta\backslash W/W_\Omega}
    \tP_\Theta\,\dot w\,\tP_\Omega,
\]
where the union is disjoint. Intersecting with $H$ gives
\[
    H=H\cap\tG
    =\bigsqcup_{w\in W_\Theta\backslash W/W_\Omega}
    H\cap(\tP_\Theta\,\dot w\,\tP_\Omega),
\]
again as a disjoint union. It remains to show that
\[
    H\cap(\tP_\Theta\,\dot w\,\tP_\Omega)
    =P_{\Theta,H}\,\dot w\,P_{\Omega,H}
\]
for each $w$. The inclusion 
$P_{\Theta,H}\,\dot w\,P_{\Omega,H}\subseteq H \cap(\tP_\Theta\,\dot w\,\tP_\Omega)$ is clear.

For the converse inclusion, let $h\in H\cap(\tP_\Theta\,\dot w\,\tP_\Omega)$, and write
$h=p_1\dot w p_2$ with $p_1\in\tP_\Theta$ and $p_2\in\tP_\Omega$.
Since $\dot w\in N_{\tG}(\tA)$, it normalizes
$\tM_\emptyset=Z_{\tG}(\tA)$. Moreover,
$\tM_\emptyset\subseteq\tP_\Theta\cap\tP_\Omega$, since the Levi subgroup
of the minimal parabolic is contained in every standard parabolic.
By Lemma~\ref{lem: nu M open}, applied to $\tbM_\emptyset$ in place of
$\tbM$, we have $\nu(\tM_\emptyset)=\bD(F)$. Thus, we may choose
$r\in\tM_\emptyset$ such that $\nu(r)=\nu(p_2)$. We can then write
\[
\begin{aligned}
    h
    =p_1\dot w p_2
    =\bigl(p_1\dot w r\dot w^{-1}\bigr)
      \dot w\bigl(r^{-1}p_2\bigr)
    =p_1'\dot w p_2',
\end{aligned}
\]
where $p_1':=p_1\dot w r\dot w^{-1}\in\tP_\Theta$ and
$p_2':=r^{-1}p_2\in\tP_\Omega$. These inclusions follow from
$\dot w r\dot w^{-1}\in\tM_\emptyset\subseteq\tP_\Theta$ and
$r\in\tM_\emptyset\subseteq\tP_\Omega$, respectively.

By construction, $\nu(p_2')=\nu(r)^{-1}\nu(p_2)=1$, so
$p_2'\in\tP_\Omega\cap G\subseteq P_{\Omega,H}$.
Furthermore, since $\bD(F)$ is abelian,
$\nu(\dot w r\dot w^{-1})=\nu(r)$, and hence
\[
\begin{aligned}
    \nu(p_1')
    =\nu(p_1)\nu(r)
    =\nu(p_1)\nu(p_2)
    =\nu(h)\nu(\dot w)^{-1}\in S,
\end{aligned}
\]
because $h,\dot w\in H=\nu^{-1}(S)$. Therefore,
$p_1'\in H\cap\tP_\Theta=P_{\Theta,H}$, and consequently
\[
    h=p_1'\dot w p_2'\in
    P_{\Theta,H}\,\dot w\,P_{\Omega,H}.
\]
This proves the desired equality.
\end{proof}


\section{Representations of $H$}\label{sec: representations H}

In this section, we apply the structure theory of $H$ established in Section~\ref{sec: structure H} to its representation theory. We begin with definitions and basic properties of restriction. We then study normalized parabolic induction and the Jacquet functor, and prove the geometrical lemma for $H$.

\subsection{Smooth induction}\label{subsec: induced reps}

Let \(\Gamma\) be an \(l\)-group. We write \(\Alg{(\Gamma)}\) for the category of smooth representations of \(\Gamma\) on complex vector spaces.

Let \(N\) be a closed subgroup of \(\Gamma\), and let \((\pi,V)\) be a smooth representation of \(N\). We denote by \(\Ind_N^\Gamma V\) the space of functions \(f:\Gamma\to V\) satisfying the following conditions:
\begin{enumerate}
    \item[(i)] \(f(ng)=\pi(n)f(g)\) for all \(n\in N\) and \(g\in\Gamma\);
    \item[(ii)] there exists a compact open subgroup \(K_f\) of \(\Gamma\) such that \(f(gk)=f(g)\) for all \(g\in\Gamma\) and \(k\in K_f\).
\end{enumerate}
We denote by \(\cInd_N^\Gamma V\) the subspace of \(\Ind_N^\Gamma V\) consisting of functions with compact support modulo \(N\). The group \(\Gamma\) acts on both spaces by right translations.

\begin{remark}\label{rem: ind agree}
If \(N\) is a closed subgroup of finite index in \(\Gamma\), then \(N\) is open, since its complement is a finite union of closed cosets. Moreover, any function \(f:\Gamma\to V\) satisfying (i) automatically satisfies (ii), because \(\pi\) is smooth. Thus, smooth induction coincides with induction, and we make no notational distinction between the two.
\end{remark}

\subsection{Restriction of representations}\label{subsec: restriction}

For a representation $\sigma$ of a normal subgroup $N\trianglelefteq\Gamma$ and $\gamma\in\Gamma$, write ${}^\gamma\sigma(y):=\sigma(\gamma^{-1}y\gamma)$ for the conjugate representation of $N$.

\begin{proposition}[Gelbart--Knapp \cite{Gelbart-Knapp}]\label{prop: GK}
    Let $\pi$ be an irreducible admissible representation of an $l$-group $\Gamma$. Let $N$ be an open normal subgroup of $\Gamma$ such that $\Gamma/N$ is finite abelian.
    Suppose that $\sigma$ is an irreducible subrepresentation of $\pi|_N$. Then,
\begin{enumerate}
    \item[(i)] The multiplicity $m$ of $\sigma$ in $\pi|_N$ is equal to the multiplicity of $\pi$ in $\Ind^\Gamma_N(\sigma)$.

    \item[(ii)] Let $\Stab_\Gamma(\sigma) = \{ \gamma \in \Gamma \mid {}^\gamma\sigma \simeq \sigma \}$. Then
    \[
        \pi|_N \simeq m \bigoplus_{\gamma \in \Gamma/\Stab_\Gamma(\sigma)} {}^\gamma\sigma.
    \]
    \item[(iii)] Denote by $X_N$ the group of characters of $\Gamma$ trivial on $N$. Define $X_N(\pi)= \{ \chi \in X_N \mid \chi \otimes \pi \simeq \pi\}$. Then
    \[
        \Ind^\Gamma_N(\sigma) \simeq m \bigoplus_{\chi \in X_N/X_N(\pi)} \chi \otimes \pi.
    \]
    \item[(iv)] We have $|X_N(\pi)|=m^2\,|\Gamma:\Stab_\Gamma(\sigma)|$ and $m^2\,|X_N:X_N(\pi)|=|\Stab_\Gamma(\sigma):N|$.
\end{enumerate}
\end{proposition}

\begin{proof}
  Assertions  (ii)-(iv) follow from Section 2 in \cite{Gelbart-Knapp}. Assertion (i) can be proved in the same way as Proposition 2.2.2 (i) from \cite{Ban-Strauch}.
\end{proof}

\begin{corollary}\label{cor: GK}

Under the assumptions of Proposition~\ref{prop: GK}, suppose that \(\pi_1\) and \(\pi_2\) are irreducible admissible representations of \(\Gamma\) such that \(\pi_1|_N\) and \(\pi_2|_N\) have a common irreducible component. Then there exists a character \(\chi\in X_N\) such that
\[
\pi_2\simeq \chi\otimes\pi_1.
\]
    
\end{corollary}

\begin{proof}
    Let \(\sigma\) be a common irreducible component of \(\pi_1|_N\) and \(\pi_2|_N\). By Proposition~\ref{prop: GK}(iii), both \(\pi_1\) and \(\pi_2\) occur as irreducible constituents of \(\Ind_N^\Gamma(\sigma)\). Hence there exists a character \(\chi\in X_N\) such that \(\pi_2\simeq\chi\otimes\pi_1\), as desired.
\end{proof}

\subsection{Basic properties of restriction from $\tG$ to $G$}\label{subsec: basic}

In this subsection, we establish several results on restriction from $\tG$ to $G$ by adapting the proofs for the case $\tG=\GL_n(F)$ and $G=\SL_n(F)$ to our general setting. Our approach relies on restriction in stages along the chain $G \leq \tZ G \leq \tG$, together with the facts that $[\tG:\tZ G]$ is finite and that $\sigma|_G$ is irreducible for every irreducible admissible representation $\sigma$ of $\tZ G$.

The following lemma is essentially \cite[Lemma 2.1]{Tadic}.

\begin{lemma}\label{lem: pi restr G}
Let $\pi$ be an irreducible admissible representation of $\tG$. Then $\pi|_G$ is a finite direct sum of irreducible representations of $G$. Moreover, if $\sigma$ is an irreducible admissible representation of $\tZ G$, then $\sigma|_G$ is irreducible.
\end{lemma}

\begin{proof}
By Proposition~\ref{prop: nu Z finite index}, $\nu(\tZ)$ has finite index in $\bD(F)$, and $\tZ G=\nu^{-1}(\nu(\tZ))$, so $\tZ G$ is closed, normal, and of finite index in $\tG$ (Theorem~\ref{thm: H general new}(ii)). By Proposition~\ref{prop: GK}, $\pi|_{\tZ G}$ is a finite direct sum of irreducible representations of $\tZ G$. Since $\pi$ is irreducible, Schur's lemma gives a central character on $\tZ$, so every $G$-invariant subspace of $\pi$ is $\tZ G$-invariant, and vice versa; hence $\pi|_G$ has the same finite length as $\pi|_{\tZ G}$.

For the second statement, Schur's lemma again gives $\sigma$ a central character on $\tZ$, so every $G$-invariant subspace of $\sigma$ is automatically $\tZ G$-invariant; irreducibility of $\sigma$ forces it to be $0$ or everything.
\end{proof}

\begin{proposition}\label{prop: sigma inequiv}
Let $\pi$ be an irreducible admissible representation of $\tG$. If $\sigma_1,\sigma_2$ are two inequivalent irreducible components of $\pi|_{\tZ G}$, then $\sigma_1|_G$ and $\sigma_2|_G$ are irreducible and inequivalent.
\end{proposition}

\begin{proof}
By Lemma~\ref{lem: pi restr G}, both $\sigma_1|_G$ and $\sigma_2|_G$ are irreducible. Suppose, for contradiction, that $\sigma_1|_G\simeq\sigma_2|_G$, and let $V_1,V_2$ be the representation spaces of $\sigma_1,\sigma_2$, respectively.

We first show that $\sigma_2\simeq\chi\otimes\sigma_1$ for a character $\chi$ of $\tZ G$ that is trivial on $G$.

Fix a linear isomorphism $A:V_1\to V_2$ intertwining $\sigma_1|_G$ and $\sigma_2|_G$, so that $A\sigma_1(g)=\sigma_2(g)A$ for all $g\in G$. For $x\in\tZ G$, define
\[
    A_x:=\sigma_2(x)^{-1}A\sigma_1(x).
\]
For $g\in G$, using the normality of $G$ in $\tZ G$, we obtain
\[
    \begin{aligned}
    A_x\sigma_1(g)
    &= \sigma_2(x)^{-1}A\sigma_1(xg)
    = \sigma_2(x)^{-1}A\sigma_1\bigl((xgx^{-1})x\bigr) \\
    &= \sigma_2(x)^{-1}\sigma_2(xgx^{-1})A\sigma_1(x)
    = \sigma_2(g)\sigma_2(x)^{-1}A\sigma_1(x)
    = \sigma_2(g)A_x.
    \end{aligned}
\]
Thus $A_x\in\Hom_G(\sigma_1|_G,\sigma_2|_G)$. Since $\sigma_1|_G\simeq\sigma_2|_G$ is irreducible, Schur's lemma gives
\[
    \dim_{\mathbb C}\Hom_G(\sigma_1|_G,\sigma_2|_G)=1.
\]
Consequently, for every $x\in\tZ G$, there exists a scalar $\mu(x)\in\mathbb C^\times$ such that $A_x=\mu(x)A$.
Then for $x_1,x_2\in\tZ G$, we have
\[
    A_{x_1x_2}
    =\sigma_2(x_2)^{-1}A_{x_1}\sigma_1(x_2)
    =\mu(x_1)A_{x_2}
    =\mu(x_1)\mu(x_2)A.
\]
Hence $\mu(x_1x_2)=\mu(x_1)\mu(x_2)$, so $\mu$ is a character of $\tZ G$. Moreover, $A_g=A$ for every $g\in G$, by the intertwining property of $A$. Thus $\mu|_G=1$.

Setting $\chi:=\mu^{-1}$, the identity $A\sigma_1(x)A^{-1}=\mu(x)\sigma_2(x)$ yields
\begin{equation}\label{eq: sig chi G}
    \sigma_2\simeq\chi\otimes\sigma_1,
    \qquad \chi|_G=1.
\end{equation}

We next show that $\chi$ is trivial on $\tZ$. Since $\tZ=Z(\tG)$ is central in $\tG$, Schur's lemma gives $\pi(z)=\omega_\pi(z)\,\mathrm{id}$ for $z\in\tZ$.
Therefore, $\tZ$ acts on every subrepresentation of $\pi|_{\tZ G}$ through $\omega_\pi$, so
$
    \omega_{\sigma_1}|_{\tZ}
    =\omega_{\sigma_2}|_{\tZ}
    =\omega_\pi|_{\tZ}.
$
On the other hand, \eqref{eq: sig chi G} implies that
\[
    \omega_{\sigma_2}(z)
    =\chi(z)\omega_{\sigma_1}(z)
    \qquad (z\in\tZ).
\]
Since $\omega_{\sigma_1}(z)\neq0$, it follows that $\chi(z)=1$ for every $z\in\tZ$. Thus $\chi$ is trivial on both $\tZ$ and $G$, and hence on $\tZ G$.

By \eqref{eq: sig chi G}, we conclude that $\sigma_2\simeq\sigma_1$, contradicting the hypothesis that $\sigma_1$ and $\sigma_2$ are inequivalent. Therefore, $\sigma_1|_G\not\simeq\sigma_2|_G$.
\end{proof}

\begin{corollary}\label{cor: pi|G}
Let $\pi$ be an irreducible admissible representation of $\tG$, and let $\rho$ be an
irreducible component of $\pi|_G$, with multiplicity $m$. Then
$\Stab_{\tG}(\rho)\supseteq\tZ G$; in particular, $\Stab_{\tG}(\rho)$ has finite index
in $\tG$. Moreover,
\[
    \pi|_G \simeq m \bigoplus_{g \in \tG/\Stab_{\tG}(\rho)} {}^g\rho,
\]
and $m$ equals the multiplicity of $\sigma$ in $\pi|_{\tZ G}$, where $\sigma$ is
any irreducible component of $\pi|_{\tZ G}$ with $\sigma|_G\simeq\rho$.
\end{corollary}

\begin{proof}
By Proposition~\ref{prop: GK}, $\pi|_{\tZ G}\simeq\bigoplus_i\sigma_i$ is a finite direct sum of irreducible representations. By Lemma~\ref{lem: pi restr G}, each $\sigma_i|_G$ is irreducible, so $\pi|_G\simeq\bigoplus_i\sigma_i|_G$ is semisimple. Since $\rho$ is an irreducible subrepresentation of $\pi|_G$, we have $\Hom_G(\rho,\sigma_i|_G)\neq0$ for some $i$, and hence $\rho\simeq\sigma|_G$ with $\sigma:=\sigma_i$, by Schur's lemma. Moreover, if $\sigma'$ is any irreducible component of $\pi|_{\tZ G}$ with $\sigma'|_G\simeq\rho$, then $\sigma'\simeq\sigma$ by Proposition~\ref{prop: sigma inequiv}; so it suffices to prove the multiplicity statement for $\sigma$.

Clearly $G\subseteq\Stab_{\tG}(\rho)$, and $\tZ$ acts trivially on $G$ by conjugation, so $\tZ G\subseteq\Stab_{\tG}(\rho)$. Since $[\tG:\tZ G]<\infty$ (Corollary~\ref{cor: ZG finite index}), $\Stab_{\tG}(\rho)$ has finite index in $\tG$.

We claim that $\Stab_{\tG}(\rho)=\Stab_{\tG}(\sigma)$. Since $G\trianglelefteq\tG$, we have ${}^g(\sigma|_G)=({}^g\sigma)|_G$ for $g\in\tG$, so ${}^g\sigma\simeq\sigma$ implies ${}^g\rho\simeq\rho$. Conversely, suppose ${}^g\rho\simeq\rho$. By Proposition~\ref{prop: GK}(ii), ${}^g\sigma$ is an irreducible component of $\pi|_{\tZ G}$, and $({}^g\sigma)|_G\simeq{}^g\rho\simeq\rho\simeq\sigma|_G$. By Proposition~\ref{prop: sigma inequiv}, ${}^g\sigma\simeq\sigma$.

By Proposition~\ref{prop: GK}(ii),
\[
  \pi|_{\tZ G}\simeq m'\bigoplus_{g\in\tG/\Stab_{\tG}(\sigma)}{}^g\sigma,
\]
where $m'$ is the multiplicity of $\sigma$ in $\pi|_{\tZ G}$. Restricting to $G$ and using the claim gives
\[
  \pi|_G\simeq m'\bigoplus_{g\in\tG/\Stab_{\tG}(\rho)}{}^g\rho.
\]
For $g,h\in\tG$ we have ${}^g\rho\simeq{}^h\rho$ if and only if $h^{-1}g\in\Stab_{\tG}(\rho)$, so the summands ${}^g\rho$ are pairwise inequivalent irreducible representations of $G$. Hence $m'$ is the multiplicity of $\rho$ in $\pi|_G$, that is, $m'=m$.
\end{proof}

Assume that $\tbG$ is split over $F$, and fix an $F$-Borel subgroup $\tbB=\tbT\tbU$, where $\tbT$ is a (split) maximal torus. Put $\tU:=\tbU(F)$. A character $\psi$ of $\tU$ is called \emph{non-degenerate} if it is trivial on $[\tU,\tU]$ and nontrivial on the root subgroup $U_\alpha=\bU_\alpha(F)$ for every simple root $\alpha$. An irreducible admissible representation $\pi$ of $\tG$ is called \emph{generic} if $\Hom_{\tU}(\pi,\psi)\neq 0$ for some non-degenerate character $\psi$.

For generic representations, the uniqueness of Whittaker models implies that $\pi|_G$ is multiplicity-free. The following proposition establishes this well-known fact. The proof combines Corollary~\ref{cor: pi|G} with the Whittaker-model argument in \cite[Proof~(1)]{HoweSilbWhy}, where it is shown that the restriction of a unitary principal series representation of $\GL_n(F)$ to $\SL_n(F)$ is multiplicity-free.

\begin{proposition}\label{prop: generic mult one}

Assume that $\tbG$ is split over $F$, and let $\pi$ be a generic irreducible admissible representation of $\tG$. Then $\pi|_G$ is a finite direct sum of pairwise inequivalent irreducible representations of $G$, each of which is generic.

\end{proposition}

\begin{proof}
Genericity for representations of $G$ is taken with respect to the same group $\tU\subseteq G$. We use two facts:
\begin{enumerate}
    \item[(I)] (Uniqueness of Whittaker models, \cite{Rodier}.) For every
    irreducible admissible representation $\rho$ of $\tG$ and every non-degenerate character $\psi$ of $\tU$, $\dim\Hom_{\tU}(\rho,\psi)\leq 1$.
    \item[(II)] For $t\in\tT$ and a character $\psi$ of $U$, put
    ${}^t\psi(u):=\psi(t^{-1}ut)$. Since
    $t\,x_\alpha(a)\,t^{-1}=x_\alpha(\alpha(t)a)$ for each simple root $\alpha$, with $\alpha(t)\in F^\times$, we have
    ${}^t\psi(x_\alpha(a))=\psi(x_\alpha(\alpha(t)^{-1}a))$. Hence ${}^t\psi$ is non-degenerate whenever $\psi$ is.
\end{enumerate}

Let $\sigma$ be an irreducible component of $\pi|_G$. 
Since $\Stab_{\tG}(\sigma)\supseteq\tZ G\supseteq G$ (Corollary~\ref{cor: pi|G}) and
$\tG=\tT G$ (Corollary~\ref{cor: tT split}), the finite set
$\tG/\Stab_{\tG}(\sigma)$ has a set of coset representatives
$\{t_1,\dots,t_r\}\subset\tT$, where $r=[\tG:\Stab_{\tG}(\sigma)]$.
Then by Corollary~\ref{cor: pi|G}, 
\[
    \pi|_G\simeq m\bigoplus_{i=1}^r\sigma_i,\qquad \sigma_i:={}^{t_i}\sigma,
\]
with the $\sigma_i$ irreducible and pairwise inequivalent.

Since $\pi$ is generic, $\Hom_{\tU}(\pi,\psi_0)\neq 0$ for some non-degenerate
character $\psi_0$ of $\tU$. As $\tU\subseteq G$, we have
$\dim\Hom_{\tU}(\pi,\psi_0)=m\sum_{i=1}^r\dim\Hom_{\tU}(\sigma_i,\psi_0),$
so
$\Hom_{\tU}(\sigma_{i_0},\psi_0)\neq0$ for some $i_0$. By (I),
\[
    1\geq\dim\Hom_{\tU}(\pi,\psi_0)\geq m\,\dim\Hom_{\tU}(\sigma_{i_0},\psi_0)\geq m,
\]
so $m=1$.

Finally, if $\lambda\in\Hom_{\tU}(\rho,\psi)$ for a smooth representation $\rho$
of $G$ and $t\in\tT$, then
\[
    \lambda\bigl(({}^t\rho (u)v\bigr)=\lambda\bigl(\rho(t^{-1}ut)v\bigr) ={}^t\psi(u)\lambda(v),
\]
so $\lambda\in\Hom_{\tU}({}^t\rho,{}^t\psi)$. Put
$s_i:=t_it_{i_0}^{-1}\in\tT$. Then ${}^{s_i}\sigma_{i_0}={}^{t_i}\sigma=\sigma_i$,
hence $\Hom_{\tU}(\sigma_i,{}^{s_i}\psi_0)\neq0$. By (II), ${}^{s_i}\psi_0$ is
non-degenerate, so each $\sigma_i$ is generic.
\end{proof}


\subsection{Normalized parabolic induction and Jacquet functors}
\label{subsec: parabolic induction H}

Let $\tbP=\tbM\tbU$ be an $F$-parabolic subgroup of $\tbG$.
Following Bernstein--Zelevinsky \cite[1.8]{Bernstein-Zelevinsky}, we write
\[
    i_{\tM}^{\tG}:\Alg{\tM}\longrightarrow\Alg{\tG}, \qquad
    r_{\tM}^{\tG}:\Alg{\tG}\longrightarrow\Alg{\tM}
\]
for the normalized parabolic induction and Jacquet functors associated
with $\tP=\tM\tU$, with the modulus-character twist
$\delta_{\tU}^{1/2}$ built into their definitions (cf.\
\cite[1.7--1.8]{Bernstein-Zelevinsky}). In particular, if $\pi$ is a
smooth representation of $\tM$, we extend it trivially to $\tU$ to
obtain a representation of $\tP$. Then
\[
    i_{\tM}^{\tG}(\pi)
    = \Ind_{\tP}^{\tG}(\delta_{\tU}^{1/2}\otimes\pi).
\]

\begin{remark}[Modulus characters]
\label{rem: mod delta}
Let $N\le\tG$ be a closed subgroup with Haar measure $dn$, and let
$x\in\tG$ normalize $N$. We define $\delta_N(x)>0$ by
\[
    \int_N f(x^{-1}nx)\,dn=\delta_N(x)\int_N f(n)\,dn,
    \qquad f\in C_c^{\infty}(N,\mathbb C).
\]
This does not depend on the choice of $dn$, and $\delta_N$ is a
character of the normalizer of $N$ in $\tG$. A closed subgroup
$L\le\tG$ is unimodular if and only if $\delta_L\equiv1$ on $L$.

We mainly use the case $N=\tU$. For $m\in\tM$ one has
\[
    \delta_{\tU}(m)
    = \bigl|\det\bigl(\mathrm{Ad}(m)
    \big|_{\mathrm{Lie}(\tbU)}\bigr)\bigr|_F,
\]
the classical modulus character of $\tP=\tM\tU$. It is trivial on $\tU$ and therefore descends to a character of $\tM$. This is precisely the character $\mathrm{mod}_{\tU}$ of
\cite[1.7--1.8]{Bernstein-Zelevinsky}; thus
$\mathrm{mod}_{\tU}=\delta_{\tU}$.
Since $\delta_{\tU}$ is defined by the action on $\tU$ alone, it is intrinsic. Its value at an element normalizing $\tU$ does not depend on whether that element is regarded as lying in $\tM$, $M_H$, or a smaller Levi subgroup.
\end{remark}

The same construction from \cite[1.8]{Bernstein-Zelevinsky} applies to $P_H=\tP\cap H$, by the following lemma.

\begin{lemma}\label{lem: (H,M,U,1)}
The data $(H,M_H,\tU,1)$ satisfy the hypotheses of
\cite[1.8]{Bernstein-Zelevinsky}.
Moreover, $\tU$ is a limit of compact subgroups, $H$ is compact modulo
$P_H$, and $H$ is unimodular.
\end{lemma}

\begin{proof}
By Proposition~\ref{prop: parabolic H}(i), $M_H$ normalizes $\tU$,
$M_H\cap\tU=\{1\}$ and $P_H=M_H\tU$. By
Proposition~\ref{prop: parabolic H}(iv), $P_H$, $M_H$ and $\tU$ are closed
in $\tG$, hence in $H$. Since $H$ is a closed subgroup of the $l$-group $\tG$, it is an $l$-group. Thus $(H,M_H,\tU,1)$ satisfies the hypotheses of \cite[1.8]{Bernstein-Zelevinsky}.

Since $\tbU$ is the unipotent radical of an $F$-parabolic subgroup of the reductive group $\tbG$, $\tU$ is a limit of compact subgroups. Namely, choose $a\in\tA$ with $|\alpha(a)|<1$ for every root $\alpha$ of $\tbA$ in $\operatorname{Lie}\tbU$. Then for any compact open subgroup $U_0\subseteq\tU$, $$\tU=\bigcup_{n\ge0}a^{-n}U_0a^{n},$$
an increasing union of compact open subgroups.

Next, we prove that $H$ is compact modulo $P_H$.
By Lemma~\ref{lem: nu M open}, $\tG=G\tP=H\tP$. Thus, the natural map
\[
    \iota: H/P_H\longrightarrow\tG/\tP,\qquad hP_H\longmapsto h\tP,
\]
is a continuous bijection. To see that $\iota$ is open, note that $H$ is normal in $\tG$ by Theorem~\ref{thm: H general new}(ii). Hence $\tP$ acts continuously on $H$ by conjugation, and we may form the semidirect product $H\rtimes\tP$, a locally compact group. 
Since $\tG$  is locally compact and second countable, its closed subgroups $H$ and $\tP$ are also locally compact and second countable, hence $\sigma$-compact. Then $H\rtimes\tP$ is also $\sigma$-compact. The map
\[
    \phi: H\rtimes\tP\longrightarrow\tG,\qquad (h,p)\longmapsto hp,
\]
is a continuous homomorphism, and it is surjective because $\tG=H\tP$. By \cite[Theorem~(5.29)]{Hewitt-Ross}, $\phi$ is open. Hence for every open $U\subseteq H$, the set $U\tP=\phi(U\times\tP)$ is open in $\tG$, so $\iota$ is open and therefore a homeomorphism. Since $\tG/\tP$ is compact, so is $H/P_H$.

Finally, since $H$ is closed and normal in $\tG$, the quotient integral formula gives
\[
    \delta_{\tG}(x)=\delta_H(x)\,\delta_{\tG/H}(xH),\qquad x\in\tG,
\]
where $x$ acts on $H$ and on $\tG/H$ by conjugation (see Remark~\ref{rem: mod delta}). Since $\tG/H\cong\bD(F)/S$ is abelian (Theorem~\ref{thm: H general new}(iii)), conjugation acts trivially on $\tG/H$, so $\delta_{\tG/H}\equiv1$. Since $\tG$ is unimodular, $\delta_H\equiv1$ on $\tG$; in particular, $H$ is unimodular.
\end{proof}

Consequently, the construction in \cite[1.7--1.8]{Bernstein-Zelevinsky} applies to $H$, and we write
\[
    i_{M_H}^{H}:\Alg{M_H}\longrightarrow\Alg{H}, \qquad
    r_{M_H}^{H}:\Alg{H}\longrightarrow\Alg{M_H}
\]
for the resulting normalized parabolic induction and Jacquet functors associated with $P_H$.
It follows that the functors $i_{M_H}^{H}$ and $r_{M_H}^{H}$ are exact and satisfy the usual basic properties, including adjointness and transitivity in stages.

For future reference, we record the following property.

\begin{corollary}[Frobenius reciprocity for $H$]
\label{cor: BZ for H}
For $\rho\in\Alg M_H$ and $\pi\in\Alg H$,
\[
    \Hom_{M_H}\bigl(r_{M_H}^{H}(\pi),\rho\bigr)
    \;\simeq\;
    \Hom_{H}\bigl(\pi,i_{M_H}^{H}(\rho)\bigr).
\]
\end{corollary}

\begin{proof}
By Lemma~\ref{lem: (H,M,U,1)}, the data
$(H,M_H,\tU,1)$ satisfy the hypotheses of
\cite[1.8]{Bernstein-Zelevinsky}. Applying
Proposition~1.9(b) of \cite{Bernstein-Zelevinsky} to these data yields the stated Frobenius reciprocity.
\end{proof}

\subsection{The Geometrical Lemma for $H$}\label{subsec: geom lemma H}

We now show that the classical Geometrical Lemma of Bernstein--Zelevinsky, computing the composite of parabolic induction followed by a Jacquet functor via a filtration indexed by double cosets, descends to $H$.

\subsubsection*{Recollection of the abstract statement}

We recall the setup from \cite[Sections 5.1--5.2]{Bernstein-Zelevinsky}. Let $\Gamma$ be an $l$-group. If $A$ is a subgroup
of $\Gamma$ and $y \in \Gamma$, we define
\[
    y(A):= \,{}^y \! A = y A y^{-1}.
\]
For a character $\chi$ of $A$ we write $y(\chi)$ for the character $x\mapsto\chi(y^{-1}xy)$ of $y(A)$.

A subgroup $\Gamma'\subset\Gamma$ is called \emph{decomposable with respect to $(A,B)$} (where $AB$ is a subgroup and $A\cap B=\{e\}$) if
\[
    \Gamma'\cap(AB)=(\Gamma'\cap A)(\Gamma'\cap B).
\]

Let $P,M,U$ and $Q,N,V$ be closed subgroups of $\Gamma$, and let $\theta$ and $\psi$ be characters of $U$ and $V$, respectively, satisfying the following conditions:
\begin{enumerate}
    \item[(A)] $MU=P$, $NV=Q$, $M\cap U=N\cap V=\{e\}$, $M$ normalises $U$ and $\theta$, and $N$ normalises $V$ and $\psi$;
    \item[(B)] $\Gamma$ is $\sigma$-compact, and $U$ and $V$ are limits of compact subgroups;
    \item[(C)] $Q$ has finitely many orbits on $X:=P\backslash\Gamma$, equipped with the quotient topology and the right $\Gamma$-action, admitting a numbering $Z_1,\dots,Z_k$ such that each partial union $Y_i=Z_1\cup\dots\cup Z_i$ is open in $X$;
    \item[(D)] for every $Q$-orbit $Z\subset X$ there exists $y\in\Gamma$ with $Py^{-1}\in Z$ such that the groups $y(P)$, $y(M)$, $y(U)$ are decomposable with respect to $(N,V)$, and the groups $y^{-1}(Q)$, $y^{-1}(N)$, $y^{-1}(V)$ are decomposable with respect to $(M,U)$. We fix such a $y=y_Z$ for each $Z$.
\end{enumerate}
Conditions (A)--(D) above are precisely conditions (1)--(4) in \cite[Section 5.1]{Bernstein-Zelevinsky}.

Under conditions (A)--(D), Bernstein and Zelevinsky
\cite[Sections 5.1--5.2]{Bernstein-Zelevinsky} construct, for each orbit $Z$,
a functor $\Phi_Z:\Alg M\to\Alg N$ as follows. Fix $Z$ and write $y=y_Z$.
Set
\[
    M':=M\cap y^{-1}(N), \quad N':=y(M)\cap N, 
\]
\[
    V':=M\cap y^{-1}(V),\ \ \psi':=y^{-1}(\psi)|_{V'}, \qquad
    U':=N\cap w(U),\ \ \theta':=y(\theta)|_{U'}.
\]
By (D), $M=M'V'$ and $N=N'U'$ satisfy the analogue of (A), and $y(M')=N'$.
The functor $\Phi_Z$ is zero unless $w(\theta)$ and $\psi$ agree on
$w(U)\cap V$. If they do, it is defined by
\begin{equation}\label{eq: PhiZ}
    \Phi_Z := i_{U',\theta'} \circ \epsilon_2 \circ y \circ \epsilon_1 \circ r_{V',\psi'},
\end{equation}
where $\epsilon_1:=\delta_U^{1/2}\,\delta_{U\cap y^{-1}(Q)}^{-1/2}$ (a character of $M'$)
and $\epsilon_2:=\delta_V^{1/2}\,\delta_{V\cap y(P)}^{-1/2}$ (a character of $N'$),
and $\epsilon_1,\epsilon_2$ denote twisting by these characters.

\begin{theorem}[{\cite[Theorem 5.2]{Bernstein-Zelevinsky}}]\label{thm: BZ 5.2}
Under conditions (A)--(D), the functor
\[
    F:=r_{V,\psi}\circ i_{U,\theta}:\Alg M\to\Alg N
\]
admits a filtration $0=F_0\subset F_1\subset\dots\subset F_k=F$ by subfunctors with $F_i/F_{i-1}\cong\Phi_{Z_i}$.
\end{theorem}

\subsubsection*{Application to $H$}

By Proposition~\ref{prop: weyl H}, every element of the Weyl group $W$ has a representative in $H$. We fix such a representative for each $w \in W$ and, by abuse of notation, denote it again by $w$.

Fix $\Theta,\Omega\subseteq\Delta$ as in Section~\ref{subsec: bruhat H}. 
Define
\begin{equation}\label{eq: [W]}
    [W_\Theta\backslash W/W_\Omega] := \{w \in W \mid 
    w^{-1}\Theta > 0, \, w\Omega >0\}.
\end{equation}
This is the canonical set of double coset representatives of least length for
$W_\Theta\backslash W/W_\Omega$.
Namely, by \cite[Prop.\ 1.1.3]{Casselman}, each double coset in $W_\Theta\backslash W/W_\Omega$ contains a unique representative $w$ of least length, and this representative is precisely the element satisfying $w^{-1}\Theta >0$ and $w\Omega >0$.

\begin{lemma}\label{lem: BZ conditions for H}
Let
\[
    P_H=\tP_\Theta\cap H,\quad M_H=\tM_\Theta\cap H,
    \qquad
    Q_H=\tP_\Omega\cap H,\quad N_H=\tM_\Omega\cap H.
\]
Then conditions (A)--(D) hold in $H$ for
\[
    (P,M,U):=(P_H,\,M_H,\,\tU_\Theta)
    \quad \text{and} \quad
    (Q,N,V):=(Q_H,\,N_H,\,\tU_\Omega),
\]
with $\theta=\psi=1$.
\end{lemma}

\begin{proof}
(A) By Proposition~\ref{prop: parabolic H}(i), applied to $\tbP_\Theta$ and to $\tbP_\Omega$, we have the Levi decompositions $P_H=M_H\tU_\Theta$ and $Q_H=N_H\tU_\Omega$. The trivial character is trivially normalised.

(B) By Lemma~\ref{lem: (H,M,U,1)}, the groups $\tU_\Theta$ and $\tU_\Omega$ are limits of compact subgroups. Moreover, the proof of that lemma shows that $H$ is $\sigma$-compact.

(C) Under $P_Hg\mapsto P_HgQ_H$, the orbits of $Q_H$ acting on $X=P_H\backslash H$ by right translation correspond bijectively to the double cosets in $P_H\backslash H/Q_H$. Since $P_H=P_{\Theta,H}$ and $Q_H=P_{\Omega,H}$, Theorem~\ref{thm: Bruhat H general} shows that there are finitely many such orbits, indexed by $W_\Theta\backslash W/W_\Omega$.

To obtain a numbering of the orbits for which the partial unions are open, and to prove (D), we use the corresponding properties of $\tG$. Bernstein and Zelevinsky proved in \cite{Bernstein-Zelevinsky} that
\[
    (\tP,\tM,\tU):=(\tP_\Theta,\tM_\Theta,\tU_\Theta)
    \quad \text{and} \quad
    (\tQ,\tN,\tV):=(\tP_\Omega,\tM_\Omega,\tU_\Omega)
\]
satisfy (A)--(D). Their indexing set is $[W_\Omega\backslash W/W_\Theta]$, where $w$ indexes the double coset $\tP w^{-1}\tQ$, numbered by a total order refining the Bruhat order as in \cite{Bernstein-Zelevinsky}. Since $w\mapsto w^{-1}$ is a bijection from $[W_\Omega\backslash W/W_\Theta]$ onto $[W_\Theta\backslash W/W_\Omega]$, the same set indexes the $Q_H$-orbits on $X$, via $w\mapsto P_Hw^{-1}Q_H$.

Here and below, $w$ denotes the representative $\dot w\in N_H(A_H)$ provided by Proposition~\ref{prop: weyl H}; in particular $w\in H$, and $w^{-1}$ denotes $\dot w^{-1}$. The proof of Theorem~\ref{thm: Bruhat H general} shows that
\[
    H\cap(\tP w^{-1}\tQ)=P_H w^{-1} Q_H
    \qquad\text{for each } w\in[W_\Omega\backslash W/W_\Theta].
\]
Hence, if $O\subseteq\tG$ is a partial union of $(\tP,\tQ)$-double cosets that is open in $\tG$, then $O\cap H$ is the corresponding partial union of $(P_H,Q_H)$-double cosets, and it is open in $H$. Since $O\cap H$ is left $P_H$-invariant and the quotient map $H\to X$ is open, its image in $X$ is open. Thus the numbering for $\tG$ induces a numbering of the $Q_H$-orbits on $X$ with open partial unions.

(D) Fix $w\in[W_\Omega\backslash W/W_\Theta]$, indexing the double coset $P_Hw^{-1}Q_H$. By \cite{Bernstein-Zelevinsky}, the groups $w(\tP)$, $w(\tM)$ and $w(\tU)$ are decomposable with respect to $(\tN,\tV)$. Let $Y\in\{\tP,\tM,\tU\}$ and $Y_H:=Y\cap H$. Since $w\in H$, we have $w(Y_H)=w(Y)\cap H$. Since $\tV=\tU_\Omega\subseteq H$, we also have
\begin{equation}\label{eq: B}
    w(Y)\cap\tV=w(Y_H)\cap\tV\subseteq H. 
\end{equation}
Therefore
\[
\begin{aligned}
    w(Y_H)\cap Q_H
    &= H\cap w(Y)\cap\tQ \\
    &= H\cap\bigl(w(Y)\cap\tN\bigr)\bigl(w(Y)\cap\tV\bigr) \\
    &= \bigl(H\cap w(Y)\cap\tN\bigr)\bigl(w(Y)\cap\tV\bigr) \\
    &= \bigl(w(Y_H)\cap N_H\bigr)\bigl(w(Y_H)\cap\tU_\Omega\bigr).
\end{aligned}
\]
Here the second equality holds because $w(Y)$ is decomposable with respect to $(\tN,\tV)$. The third follows from Lemma~\ref{lem: modular law} applied to $B=H$, $C=w(Y)\cap\tN$ and $A=w(Y)\cap\tV$, which is contained in $B$ by \eqref{eq: B}.

This proves that $w(P_H)$, $w(M_H)$ and $w(\tU_\Theta)$ are decomposable with respect to $(N_H,\tU_\Omega)$.
The mirror statement that $w^{-1}(Q_H)$, $w^{-1}(N_H)$, and $w^{-1}(\tU_\Omega)$ are decomposable with respect to $(M_H,\tU_\Theta)$ follows by similar arguments.
\end{proof}

\begin{lemma}[Geometrical Lemma for $H$]\label{lem: geom lemma H}

For $\Theta,\Omega\subseteq\Delta$, the functor
\[
    F:=r_{N_H}^{H}\circ i_{M_H}^{H}:\Alg M_H\to\Alg N_H
\]
admits a filtration
\[
    0=F_0\subset F_1\subset\dots\subset F_k=F
\]
with successive quotients $F_i/F_{i-1}\cong\Phi_{Z_i}$, 
where $\Phi_{Z_i}$ is as in \eqref{eq: PhiZ}.

\end{lemma}

\begin{proof}
This follows immediately from Theorem~\ref{thm: BZ 5.2}, applied to the data shown in Lemma~\ref{lem: BZ conditions for H} to satisfy conditions (A)--(D).
\end{proof}

\subsection{The classical form of the Geometrical Lemma }\label{subsec: geom lemma classical}

The abstract filtration of Lemma~\ref{lem: geom lemma H} admits a direct description in terms of smaller Levi subgroups, exactly as in \cite[2.12]{Bernstein-Zelevinsky} for $\tG$.

Let $\Theta,\Omega\subseteq\Delta$ and $w\in[W_\Theta\backslash W/W_\Omega]$; as before, we write $w$ also for its representative $\dot w\in N_H(A_H)$, so that $w\in H$.

By \cite[Proposition~1.3.3]{Casselman}, $w^{-1}(\tP_\Theta)\cap\tM_\Omega$ is the standard parabolic subgroup of $\tM_\Omega$ attached to $\Omega\cap w^{-1}(\Theta)$. Its Levi factor is $w^{-1}(\tM_\Theta)\cap\tM_\Omega$ and its unipotent radical is $w^{-1}(\tU_\Theta)\cap\tM_\Omega$.
Applying the same result to $w^{-1}\in[W_\Omega\backslash W/W_\Theta]$, we find that $w(\tP_\Omega)\cap\tM_\Theta$ is the standard parabolic subgroup of $\tM_\Theta$ attached to $\Theta\cap w(\Omega)$. Its Levi factor is $w(\tM_\Omega)\cap\tM_\Theta$ and its unipotent radical is $w(\tU_\Omega)\cap\tM_\Theta$.

As before, let $P_H=\tP_\Theta\cap H$ and $Q_H=\tP_\Omega\cap H$, with Levi subgroups $M_H=\tM_\Theta\cap H$ and $N_H=\tM_\Omega\cap H$.
We can apply the construction of parabolic subgroups from Proposition~\ref{prop: parabolic H} to the reductive groups $M_H$ and $N_H$.
Since $w\in H$, we have
\[
   (w^{-1}(\tP_\Theta)\cap\tM_\Omega)\cap N_H = w^{-1}(P_H)\cap N_H.
\]
This is therefore a parabolic subgroup of $N_H$, with Levi decomposition
\[
   w^{-1}(P_H)\cap N_H
   =\bigl(w^{-1}(M_H)\cap N_H\bigr)\bigl(w^{-1}(\tU_\Theta)\cap\tM_\Omega\bigr).
\]
Similarly,
\[
   M_H\cap w(Q_H)=\bigl(M_H\cap w(N_H)\bigr)\bigl(\tM_\Theta\cap w(\tU_\Omega)\bigr)
\]
is a parabolic subgroup of $M_H$.
By Section~\ref{subsec: parabolic induction H}, we obtain the normalized induction and Jacquet functors
\[
\begin{aligned}
     i_{w^{-1}(M_H)\cap N_H}^{N_H} &\colon \Alg(w^{-1}(M_H)\cap N_H)\to\Alg N_H,
     \\
     r_{M_H\cap w(N_H)}^{M_H} &\colon \Alg M_H\to\Alg(M_H\cap w(N_H)).    
\end{aligned}
\]
Conjugation by $w^{-1}$, namely $x\mapsto w^{-1}xw$, restricts to an isomorphism of topological groups
\[
    M_H\cap w(N_H)\xrightarrow{\ \sim\ } w^{-1}(M_H)\cap N_H.
\]
It therefore induces an isomorphism of categories
\[
    w^{-1}\colon\Alg(M_H\cap w(N_H))\to\Alg(w^{-1}(M_H)\cap N_H).
\]

\begin{theorem}[Geometrical Lemma for $H$, classical form]\label{thm: geom lemma H classical}

Let $\Theta,\Omega\subseteq\Delta$, and let $P_H=\tP_\Theta\cap H$ and $Q_H=\tP_\Omega\cap H$, with Levi subgroups $M_H=\tM_\Theta\cap H$ and $N_H=\tM_\Omega\cap H$.
The functor
\[
    F=r_{N_H}^{H}\circ i_{M_H}^{H}:\Alg M_H\to\Alg N_H
\]
admits a filtration whose successive quotients are the functors
\[
    F_w^H \;:=\; i_{w^{-1}(M_H)\cap N_H}^{N_H}\circ w^{-1}\circ r_{M_H\cap w(N_H)}^{M_H},
\]
indexed by $w\in [W_\Theta\backslash W/W_\Omega]$.
More precisely, enumerate $[W_\Theta\backslash W/W_\Omega]=\{w_1,\dots,w_k\}$ so that $w_i\le w_j$ in the Bruhat order implies $j\le i$. Then $F$ admits a filtration
\[
    0=F_0\subset F_1\subset\dots\subset F_k=F
\]
by subfunctors such that
\[
    F_i/F_{i-1}\cong F_{w_i}^H
\]
for each $i=1,\dots,k$.

\end{theorem}

\begin{proof}
Write $P=P_H$, $Q=Q_H$, $M=M_H$, $N=N_H$, and let $U$, $V$ be the unipotent
radicals of $P$, $Q$, so that conditions (A)--(D) hold with $\theta$, $\psi$
trivial (Lemma~\ref{lem: BZ conditions for H}). By Lemma~\ref{lem: geom lemma H},
$F$ admits a filtration with subquotients $\Phi_{Z_i}$. By the proof of
Lemma~\ref{lem: BZ conditions for H}, the $Q$-orbits on $P\backslash H$ are the
sets $P\backslash PwQ$ for $w\in[W_\Theta\backslash W/W_\Omega]$, and the ordering
in the statement makes the partial unions of orbits open.

Fix $w\in[W_\Theta\backslash W/W_\Omega]$ and set $u:=w^{-1}$, where we use the
same letters for representatives in $H\cap N_{\tG}(\tA)$. Then
$Pu^{-1}=Pw$ lies in the orbit $Z(u):=P\backslash PwQ$, and it remains to
identify $\Phi_{Z(u)}$ with $F_w^H$. We apply \eqref{eq: PhiZ}. 
Then
\[
    \Phi_{Z(u)} = i_{U',\theta'}\circ u\circ\epsilon\circ r_{V',\psi'},
    \qquad \epsilon:=\epsilon_1\cdot u^{-1}(\epsilon_2),
\]
where $\epsilon$ is the character of $M'$ given by
\[
    \epsilon(m)=\delta_U^{1/2}(m)\,\delta_{U\cap u^{-1}(Q)}^{-1/2}(m)\,
    \delta_V^{1/2}(umu^{-1})\,\delta_{V\cap u(P)}^{-1/2}(umu^{-1}).
\]

Since $\theta$ and $\psi$ are trivial, so
are $\theta'$ and $\psi'$. We can check directly that
$r_{V',\psi'}=r_{M_H\cap w(N_H)}^{M_H}$ and $i_{U',\theta'}=i_{w^{-1}(M_H)\cap N_H}^{N_H}$. Then
\[
    \Phi_{Z(u)}=i_{w^{-1}(M_H)\cap N_H}^{N_H}\circ w^{-1}\circ\epsilon\circ r_{M_H\cap w(N_H)}^{M_H}.
\]

It remains to prove that $\epsilon$ is trivial. Let $\tP=\tP_\Theta$,
$\tQ=\tP_\Omega$ with unipotent radicals $\tU$, $\tV$, and let $\tilde\epsilon$ be the character of $\tM_\Theta\cap w(\tM_\Omega)$ defined by the same formula as $\epsilon$ with $\tP,\tQ,\tU,\tV$ in place of $P,Q,U,V$.
Since $U=\tU$ and $V=\tV$ are contained in $H$, and $u\in H$, we have
$U\cap u^{-1}(Q)=\tU\cap u^{-1}(\tQ)$ and $V\cap u(P)=\tV\cap u(\tP)$. Hence all modulus characters in the formula for $\epsilon$ are the restrictions of the corresponding ones for $\tG$ (Remark~\ref{rem: mod delta}). By \cite[6.3--6.4]{Bernstein-Zelevinsky},
$\tilde\epsilon\equiv1$, and hence $\epsilon\equiv1$.

Therefore, $\Phi_{Z(u)}\cong F_w^H$ for every $w\in[W_\Theta\backslash W/W_\Omega]$. Consequently, the filtration of $F$ from Lemma~\ref{lem: geom lemma H} has successive quotients $F_i/F_{i-1}\cong F_{w_i}^H$.
\end{proof}


\section{Application: restriction from $\GSpin_{2n+1}(F)$ to $\Spin_{2n+1}(F)$}\label{sec: application}


In this section, we assume that the residual characteristic of $F$ is odd. We consider the split groups
\[
    \tbG=\GSpin_m \quad \text{and} \quad \bG=\Spin_m
\]
and study the restriction from $\tG=\GSpin_m(F)$ to $G=\Spin_m(F)$. 

We determine the number of irreducible components in the restriction of generic supercuspidal representations (see Proposition~\ref{prop: restr cusp}), using the subgroups of $\tG$ of index two associated with quadratic extensions of $F$.
In addition, we give sufficient conditions for the restriction of a discrete series representation from $\GSpin_{2n+1}(F)$ to $\Spin_{2n+1}(F)$ to be multiplicity free (Theorem~\ref{thm: multipl free}).

\subsection{General Spin groups}

For $m\geq 3$, let $\Spin_m$ denote the simply connected semisimple double cover of the split group $\SO_m$. It fits into the central exact sequence
\[
    1\longrightarrow\mu_2 \longrightarrow\Spin_m
    \overset{f}{\longrightarrow}\SO_m \longrightarrow1.
\]
We denote by $c$ the nontrivial element of $\ker(f)\cong \mu_2$. 
Following \cite{Asgari2002, Asgari-Shahidi}, we define
\begin{equation}\label{eq: def GSpin}
    \GSpin_m = (\GL_1\times\Spin_m)/ \{(1,1),(-1,c)\}.
\end{equation}
The derived subgroup of $\tbG=\GSpin_m$ is isomorphic to $\Spin_m$. We identify these two groups and regard $\bG=\Spin_m$ as a subgroup of $\GSpin_m$. More precisely, the embedding is given by $s\mapsto[(1,s)]$.
The kernel of the composite map
\[
    \GL_1\times\Spin_m\longrightarrow \GSpin_m\longrightarrow
    \GSpin_m/\Spin_m
\]
is $\{\pm1\}\times\Spin_m$. It follows that
\[
    \bD:=\tbG/\bG \cong \GL_1/\{\pm1\} \cong \GL_1,
\]
where the last isomorphism is induced by the squaring isogeny. Passing to $F$-points, we obtain the exact sequence
\[
    1 \longrightarrow \Spin_{m}(F) \longrightarrow \GSpin_{m}(F)
    \overset{\nu}{\longrightarrow} F^\times \longrightarrow 1,
\]
where we use the identification $\bD(F)\cong F^\times$.

We refer to \cite[Prop.~2.4]{Asgari2002} for the root datum $(X,\Phi,X^\vee,\Phi^\vee)$ of $\GSpin_m$. 
The character and cocharacter lattices are given by
\[
X = \mathbb Z e_0\oplus \mathbb Z e_1\oplus\cdots\oplus\mathbb Z e_n,
\qquad
X^\vee = \mathbb Z e_0^*\oplus \mathbb Z e_1^*\oplus\cdots\oplus\mathbb Z e_n^*,
\]
with the standard $\mathbb Z$-pairing $\langle e_i,e_j^*\rangle=\delta_{ij}$.

Let $\tbT$ be the corresponding maximal $F$-split torus of $\tbG$. Its group of $F$-points, $\tT=\tbT(F)$, is parametrized by
\[
t = e_0^*(t_0)\,e_1^*(t_1)\cdots e_n^*(t_n),
\qquad t_0,\dots,t_n\in F^\times,
\]
so that $\tT\cong (F^\times)^{n+1}$.
An explicit description of the Weyl group of $\GSpin_m(F)$ and its action on $\tT$ and on representations of Levi subgroups can be found in \cite[Section 2]{Ban-Goldberg}.

\begin{proposition}\label{prop: nu torus}
For
$t=e_0^*(t_0)e_1^*(t_1)\cdots e_n^*(t_n)\in \tT$,
\begin{equation}\label{eq: nu formula}
\nu(t) = t_0^2\, t_1\, t_2\cdots t_n .
\end{equation}
\end{proposition}

\begin{proof}
We give a brief outline of the proof. Since $\Spin_m$ is simply connected, its cocharacter lattice is the coroot lattice $\mathbb Z\Phi^\vee$. As $\Spin_m=\ker\nu$, the character $\nu$ vanishes on every simple coroot; that is,
\[
\langle \nu,\alpha_i^\vee\rangle=0,
\qquad i=1,\dots,n.
\]
Write $\nu=\sum_{i=0}^n c_i e_i\in X$.
Using the description of the simple coroots in \cite[Prop.~2.4]{Asgari2002}, a direct computation, together with the fact that $\nu$ is primitive, yields $\nu = 2e_0+e_1+e_2+\cdots+e_n.$
\end{proof}

Recall that $\tbZ$ denotes the center of $\tbG$ and $\tZ=\tbZ(F)$.
By \cite[Prop.2.3]{Asgari-Shahidi}, 
\[
    \tbZ^\circ(F)=\{e_0^*(a):a\in F^\times\}.
\]
From \eqref{eq: nu formula},  
$\nu( e_0^*(a))=a^2$. It follows that
\[
    \nu(\tbZ^\circ(F))=(F^\times)^2.
\]
By \cite[Remark 2.4]{Asgari-Shahidi}, $\tZ=\tbZ^\circ(F)$ if $m$ is odd, while $\tZ=\tbZ^\circ(F) \cup z'\tbZ^\circ(F)$ for some $z'\in G$ if $m$ is even. Since $\nu(z')=1$, in either case $\nu(\tZ)=\nu(\tZ^\circ)$, and hence
\begin{equation}\label{eq: Z Gspin}
  \nu(\tZ)=(F^\times)^2.
\end{equation}

\subsection{Restriction of supercuspidal representations}\label{sec: supercuspidal}

In this subsection, we consider irreducible supercuspidal representations of $\GSpin_m(F)$ that can be obtained by compact induction from an open subgroup that is compact modulo the center $\tZ$. We show that the restriction is always reducible, with two (counting multiplicities) or four components.

\begin{remark}\label{rem: Yu}
    J.-K. Yu's construction \cite{Yu} guarantees that any supercuspidal representation of $\GSpin_m(F)$ and $\Spin_m(F)$ is of this form, provided that $p$ does not divide $|W|$. There is also an alternative construction of supercuspidal representations of $\Spin_m(F)$ in \cite{NgoCuspidal}, using types as in \cite{Bushnell-Kutzko} and \cite{Stevens}, for any $p \ne 2$. Moreover, progress toward proving exhaustion is made in \cite{NgoExhaustion}.
\end{remark}

Define
\[
    H:= \nu^{-1}((F^\times)^2).
\]
In the notation of Section~\ref{sec: H general}, $H=H_S$, where $S=(F^\times)^2$.  By \eqref{eq: Z Gspin}, since $G=\ker \nu$, we have
\[
    \tZ G \;=\; \nu^{-1}(\nu(\tZ)) \;=\; \nu^{-1}((F^\times)^2) \;=\; H.
\]
Since $p$ is odd, $|F^\times/(F^\times)^2|=4$, so by Theorem~\ref{thm: H general new}(ii),
\[
    [\tG:H]=[\bD(F):S]=[F^\times:(F^\times)^2]=4.
\]

Let $X_H$ denote the group of characters of $\tG$ trivial on $H$. By Theorem~\ref{thm: H general new}(iv), $X_H\cong\widehat{\bD(F)/S}=\widehat{F^\times/(F^\times)^2}$, the group of the four quadratic characters of $F^\times$ (including the trivial one). Explicitly,
\[
    X_H = \{1,\eta,\chi,\eta\chi\},
\]
where $\eta$ is the unramified quadratic character of $F^\times$ (so $\eta|_{\cO_F^\times}=1$) and $\chi$ is a fixed ramified quadratic character of $F^\times$. For $\theta\in X_H$, set
\[
    \tG_\theta \;:=\; \{g\in\tG \mid \theta(\nu(g))=1\} \;=\; (\theta\circ\nu)^{-1}(1),
\]
a subgroup of index two in $\tG$ (for $\theta\ne 1$), open and closed since $\theta\circ\nu$ is a continuous map to the discrete group $\{\pm1\}$; in the notation of Section~\ref{sec: H general}, $\tG_\theta=H_{\ker\theta}$. By construction
\[
    H \;=\; \tG_\eta\cap\tG_\chi \;=\; \tG_\eta\cap\tG_{\eta\chi} \;=\; \tG_\chi\cap\tG_{\eta\chi}.
\]

\begin{lemma}\label{lem: K in Geta}
For every compact open subgroup $K\subset\tG$, $K\subset\tG_\eta$.
\end{lemma}

\begin{proof}
Since $\nu:\tG\to F^\times$ is continuous (Lemma~\ref{lem: nu open}) and $K$ is compact, $\nu(K)$ is a compact subgroup of $F^\times$. The valuation $v:F^\times\to\mathbb Z$ is continuous to the discrete group $\mathbb Z$, so $v(\nu(K))$ is a compact, hence finite, subgroup of $\mathbb Z$; the only such subgroup is $\{0\}$. Thus $\nu(K)\subset\ker v=\cO_F^\times$. Since $\eta$ is unramified, $\eta|_{\cO_F^\times}=1$, so $\eta(\nu(K))=\{1\}$, i.e.\ $K\subset\tG_\eta$.
\end{proof}

Recall the notation introduced in Proposition~\ref{prop: GK}: if $\pi$ is an irreducible representation of $\tG$, we define
\[
    X_H(\pi) = \{ \theta \in X_H \mid \theta \otimes \pi \simeq \pi\}.
\]

\begin{proposition}\label{prop: restr cusp}

Assume that $p$ is odd. Let $\pi$ be an irreducible supercuspidal representation of $\tG=\GSpin_m(F)$ of the form
\[
    \pi \;=\; \cInd_{\tZ K}^{\tG}\rho,
\]
where $K$ is a compact open subgroup of $\tG$ and $\rho$ is a smooth irreducible finite-dimensional representation of $\tZ K$.

\begin{enumerate}

    \item[(i)] Let $\eta$ be the unique unramified character in $X_H$. Then $\eta \in X_H(\pi)$.

    \item[(ii)] The restriction  $\pi|_G$ is always reducible. 
    More specifically,
    \begin{enumerate}
        \item If $X_H(\pi) = \langle \eta \rangle$, then $\pi|_G$ has two components, each with multiplicity one. 

        \item If $X_H(\pi) = X_H,$ then $\pi|_G$ either has four components, each with multiplicity one, or one component with multiplicity two.
    \end{enumerate}

\end{enumerate}

\end{proposition}

\begin{proof}
(i) Since $\tZ\subset H\subset\tG_\eta$ and $K\subset\tG_\eta$ (Lemma~\ref{lem: K in Geta}), we have $\tZ K\subset\tG_\eta=\ker(\eta\circ\nu).$
Thus $\eta|_{\tZ K}=1$. Then
\[
    \eta\otimes\pi
    \;\cong\;
    \cInd_{\tZ K}^{\tG}
    \bigl(\eta|_{\tZ K}\otimes\rho\bigr)
    \;=\;
    \cInd_{\tZ K}^{\tG}\rho
    \;=\;
    \pi.
\]
Hence $\eta\otimes\pi\simeq\pi$, and therefore
$\eta\in X_H(\pi)$.

(ii) Recall that $H=\tZ G$. By Lemma~\ref{lem: pi restr G},
$\pi|_H$ is a finite direct sum of irreducible admissible representations of
$H$, and the restriction to $G$ of each such representation is irreducible.
Moreover, by Proposition~\ref{prop: sigma inequiv}, inequivalent components of
$\pi|_H$ have inequivalent irreducible restrictions to $G$. Hence the map
\[
    \sigma\longmapsto \sigma|_G
\]
induces a bijection between the sets of inequivalent components of $\pi|_H$
and $\pi|_G$. In particular, both restrictions have the same number $N$ of
inequivalent components, and corresponding components occur with the same
multiplicity.

Fix a component $\sigma$ of $\pi|_H$, and let $m$ denote its multiplicity in
$\pi|_H$. By Proposition~\ref{prop: GK},
\[
    \pi|_H
    \cong
    m\bigoplus_{g\in\tG/\Stab_{\tG}(\sigma)}{}^g\sigma,
\]
so that $N=|\tG:\Stab_{\tG}(\sigma)|.$
Moreover, by part~(iv) of the same proposition,
\[
    |X_H(\pi)|
    =
    m^2|\tG:\Stab_{\tG}(\sigma)|
    \qquad\text{and}\qquad
    m^2|X_H:X_H(\pi)|
    =
    |\Stab_{\tG}(\sigma):H|.
\]

If $X_H(\pi)=\langle\eta\rangle$, then $m^2|\tG:\Stab_{\tG}(\sigma)|=2.$
It follows that $m=1$ and $ N=|\tG:\Stab_{\tG}(\sigma)|=2.$
Thus $\pi|_G$ has two inequivalent components, each with multiplicity one.

If $X_H(\pi)=X_H$, then $ m^2|\tG:\Stab_{\tG}(\sigma)|=4.$
Hence either $ m=1$ and $ N=|\tG:\Stab_{\tG}(\sigma)|=4$, or $ m=2$ and $N=|\tG:\Stab_{\tG}(\sigma)|=1$.
Thus $\pi|_G$ either has four inequivalent components, each with multiplicity one, or has one component with multiplicity two.
\end{proof}

\begin{remark}

The decomposition in Proposition~\ref{prop: restr cusp} is reminiscent of the restriction of supercuspidal representations from $\GL_2(F)$ to $\SL_2(F)$ \cite{Lab-Lang, Shelstad}. This is not surprising, since in both cases $\bD(F) \cong F^\times$ and $\nu(\tZ)=(F^\times)^2$, while Lemma~\ref{lem: K in Geta} guarantees reducibility.

\end{remark}


\subsection{Discrete series representations}\label{sec: discrete}


Next, we consider discrete series representations of $\GSpin_{2n+1}(F)$.
Our approach relies on the classification of these representations due to Kim and Mati\'c \cite{Kim-Matic}. Their classification, formulated in terms of Jordan blocks and admissible triples, will be used implicitly throughout the proof and is not recalled here. We refer the reader to \cite{Kim-Matic} for the full classification. Instead, we introduce only the notions needed for our argument.

To apply inductive arguments, we introduce the following notation:
\[
    \tG_n:=\GSpin_{2n+1}(F)
    \quad\text{and}\quad
    G_n:=\Spin_{2n+1}(F).
\]
For \(k\leq n\), the group $\GL_k(F)\times \tG_{n-k}$
is isomorphic to the Levi factor $\tM_{(k)}$ of a standard maximal parabolic subgroup
\(\tP_{(k)}\) of \(\tG_n\). For smooth representations $\tau$ of
\(\GL_k(F)\) and $\pi$ of \(\tG_{n-k}\), we write
\[
    \tau \rtimes \pi
    :=i_{\tM_{(k)}}^{\tG_n}(\tau\otimes\pi)
\]
for the normalized parabolically induced representation. Similarly, for smooth representations $\tau$ and $\tau'$ of
$\GL_k(F)$ and $\GL_{k'}(F)$, respectively, we write
$\tau \times \tau'$ for the normalized parabolically induced representation of $\GL_{k+k'}(F)$.

We denote by $R(\tG_n)$ (respectively, $R(\GL_k(F))$) the
Grothendieck group of the category of smooth finite-length
representations of $\tG_n$ (respectively, $\GL_k(F)$).
Set
\[
    R(\GL) = \bigoplus_{k \ge 0} R(\GL_k(F))
    \quad \text{and} \quad
    R(\tG) = \bigoplus_{n \ge 0} R(\tG_n).
\]
For $\pi \in R(\tG_n)$ and $1 \le k \le n$, let
$r_{(k)}(\pi)$ denote the normalized Jacquet module of $\pi$
with respect to $P_{(k)}$, viewed, after semisimplification,
as an element of $R(\GL_k) \otimes R(\tG_{n-k})$.
Define
\[
  \mu^*(\pi) := 1 \otimes \pi + \sum_{k=1}^{n} r_{(k)}(\pi)
  \in R(\GL) \otimes R(\tG).
\]

\subsubsection*{Segments in $\GL_n(F)$}

Let $\rho$ be an irreducible supercuspidal unitary representation
of $\GL_{n_\rho}(F)$, and let $a \le b$ be real numbers such that
$b-a \in \Z_{\ge 0}$. Let
$\Delta=[\nm{a}\rho,\nm{b}\rho]$ be the corresponding segment.
If $a>0$, we say that $\Delta$ is {\em strongly positive}.

The induced representation
$
  \nm{b}\rho \times \nm{b-1}\rho \times \cdots \times \nm{a}\rho
$
of $\GL_{(b-a+1)n_\rho}(F)$ has a unique irreducible
subrepresentation, which we denote by
\[
   \delta(\Delta) \quad \text{or} \quad
   \delta\big([\nm{a}\rho,\nm{b}\rho]\big).
\]
This is an essentially square-integrable representation of
$\GL_{(b-a+1)n_\rho}(F)$. More precisely, $\delta(\Delta)=e(\Delta)\delta_u,$
where $e(\Delta)=\frac{a+b}{2}$ and $\delta_u$ is
square-integrable (and hence unitary).

\subsubsection*{Jordan blocks and partial supercuspidal support}

Let \(\pi\) be an irreducible discrete series representation of \(\tG_n\). Associated with \(\pi\) are:
\begin{itemize}
    \item the set of Jordan blocks \(\Jord(\pi)\);
    \item the partial cuspidal support \(\pi_{\mathrm{cusp}}\); and
    \item the \(\epsilon\)-function \(\epsilon_\pi\).
\end{itemize}
The set of Jordan blocks \(\Jord(\pi)\) consists of pairs \((a,\rho)\), where \(\rho\in R(\GL)\) is an irreducible, essentially self-dual, cuspidal, unitarizable representation, and \(a\) is a positive integer satisfying the conditions in Definition~2 of \cite{Kim-Matic}. The notion of an essentially self-dual representation is defined in Remark~1 of \cite{Kim-Matic}.

For such a \(\rho\), we write
\[
    \Jord_\rho(\pi) := \{\, a : (a,\rho)\in \Jord(\pi) \,\}.
\]
If \(\Jord_\rho(\pi)\neq\emptyset\) and \(a\in\Jord_\rho(\pi)\), we define
\[
    a_- := \max\{\, b\in \Jord_\rho(\pi) : b<a \,\},
\]
whenever the set on the right-hand side is nonempty. Otherwise, \(a_-\) is left undefined. Thus, \(a_-\) is the predecessor of \(a\) in \(\Jord_\rho(\pi)\).

The \emph{partial cuspidal support} of \(\pi\) is an irreducible cuspidal representation \(\pi_{\mathrm{cusp}}\) of \(\tG_s\), for some \(0\leq s\leq n\), such that there exists a finite-length smooth representation \(\tau\) of \(\GL_{n-s}(F)\) satisfying
\[
    \pi\hookrightarrow \tau\rtimes\pi_{\mathrm{cusp}}.
\]
The partial cuspidal support $\pi_{\cusp}$ is unique up to isomorphism (see \cite[\S3]{Kim-Matic}). Throughout this section, \(\pi_{\mathrm{cusp}}\) denotes the partial cuspidal support of the representation \(\pi\) under consideration.

The \emph{\(\epsilon\)-function} \(\epsilon_\pi\) takes values in \(\{\pm1\}\) and is defined on a subset of
\[
    \Jord(\pi)\cup\bigl(\Jord(\pi)\times\Jord(\pi)\bigr)
\]
(see Definition~3 of \cite{Kim-Matic}). Suppose that \(a\in\Jord_\rho(\pi)\) and that \(a_-\) is defined. Then
$\epsilon_\pi\bigl((a_-,\rho),(a,\rho)\bigr)$ is defined. Moreover,
\[
  \epsilon_\pi\bigl((a_-,\rho),(a,\rho)\bigr) = 1
\]
if there exists an irreducible representation \(\pi'\) of some \(G_{n'}\) such that
\begin{equation}\label{eq:eps-pair}
  \pi \hookrightarrow
  \delta\Bigl(\bigl[\num^{\frac{a_-+1}{2}} \rho,\,
  \num^{\frac{a-1}{2}} \rho\bigr]\Bigr) \rtimes \pi'.
\end{equation}
Otherwise, $\epsilon_\pi\bigl((a_-,\rho),(a,\rho)\bigr) = -1.$

An irreducible representation $\pi$ of $\tG_n$ is \emph{strongly positive} if for every embedding
\[
  \pi \hooklongrightarrow \nm{s_1}\rho_1 \times \cdots \times \nm{s_k}\rho_k
  \rtimes \pi_{\mathrm{cusp}},
\]
where $\rho_1, \dots, \rho_k$ are irreducible unitary cuspidal
representations of general linear groups and $s_1, \dots, s_k \in \R$, 
we have $s_i > 0$ for every $i = 1, \dots, k$.
By \cite[Proposition 15]{Kim-Matic}, a discrete series representation $\pi$ is strongly positive if and only if $\epsilon_\pi((a_-,\rho),(a,\rho)) = -1$ for all $(a,\rho)\in\Jord(\pi)$ such that $a_-$ is defined.

\begin{lemma}\label{lem: strong positive}

Let $\pi$ be a strongly positive representation of $\tG_n$, and let $\lambda$ be an irreducible supercuspidal subquotient of a Jacquet module $r_{\tM}^{\tG_n}(\pi)$. Write
\[
    \lambda = \nm{s_1}\rho_1 \otimes \cdots \otimes \nm{s_k}\rho_k \otimes \tau,
\]
where $\rho_1, \dots, \rho_k$ are irreducible unitary cuspidal representations of general linear groups, $s_1, \dots, s_k \in \R$, and $\tau$ is an irreducible supercuspidal representation of $\tG_m$. Then $s_i > 0$ for every $i = 1, \dots, k$.

\end{lemma}

\begin{proof}
  By \cite[Lemma 3.1]{Moe-Tadic} 
  (see also \cite[Theorem 2.4]{Bernstein-Zelevinsky}),
  \[
    \pi \hooklongrightarrow i_{\tM}^{\tG_n}(\lambda)
    = \nm{s_1}\rho_1 \times \cdots \times \nm{s_k}\rho_k \rtimes \tau .
  \]
  The definition of strongly positive representations now implies $s_i > 0$ for all $i$.
\end{proof}

\begin{lemma}\label{lem: segments 0}
Let $\pi$ be an irreducible discrete series representation of $\tG_n$, and let $\rho$ be a
unitary essentially self-dual cuspidal representation of some $\GL_{d}(F)$. Suppose that
\[
    \pi \hooklongrightarrow \delta\bigl([\num^{y}\rho,\num^{\frac{b-1}{2}}\rho]\bigr) \rtimes\pi_0
\]
for some irreducible representation $\pi_0$ and some real numbers $y\le 0$ and $b$ satisfying
$\frac{b-1}{2}-y\in\mathbb{Z}_{\ge0}$. Then $b\in\Jord_{\rho}(\pi)$, the predecessor $b\_$ of $b$
in $\Jord_\rho(\pi)$ is defined, $b\_\ge1-2y$, and $\epsilon_\pi((b\_,\rho),(b,\rho))=1$.
\end{lemma}

\begin{proof}
Since
$\delta([\num^{y}\rho,\num^{\frac{b-1}{2}}\rho])\hooklongrightarrow
\num^{\frac{b-1}{2}}\rho\times\delta([\num^{y}\rho,\num^{\frac{b-3}{2}}\rho])$
(where the second factor is omitted if $y=\frac{b-1}{2}$), we have
\[
    \pi\hooklongrightarrow\num^{\frac{b-1}{2}}\rho\rtimes
    \bigl(\delta([\num^{y}\rho,\num^{\frac{b-3}{2}}\rho])\rtimes\pi_0\bigr).
\]
By \cite[Lemma~3.2]{Moe-Tadic}, there is an irreducible representation $\pi_1$ such that
$\pi\hookrightarrow\num^{\frac{b-1}{2}}\rho\rtimes\pi_1$. Hence $b\in\Jord_{\rho}(\pi)$ by
\cite[Lemma~9]{Kim-Matic}.

Consider the set $Y$ of all $y'\in\R$ with $\frac{b-1}{2}-y'\in\mathbb{Z}_{\ge0}$ for which there
exists an irreducible representation $\pi'$ such that
$\pi\hookrightarrow\delta([\num^{y'}\rho,\num^{\frac{b-1}{2}}\rho])\rtimes\pi'$.
By assumption, $y\in Y$. For every $y'\in Y$, the square-integrability criterion
\cite[Proposition~4]{Kim-Matic} gives $y'+\frac{b-1}{2}>0$. Therefore $Y$ is a finite set, and
we let $y_{\min}$ be its smallest element. Then $y_{\min}\le y\le 0$. By
\cite[Corollary~13]{Kim-Matic}, $1-2y_{\min}\in\Jord_{\rho}(\pi)$. Moreover,
$y_{\min}+\frac{b-1}{2}>0$ is equivalent to $1-2y_{\min}<b$. Hence $b\_$ is defined and
$b\_\ge 1-2y_{\min}$.

Suppose that $b\_>1-2y_{\min}$. Then $y_{\min}\le0\le\frac{b\_-1}{2}$ and, since $b\_\le b-2$,
also $\frac{b\_+1}{2}\le\frac{b-1}{2}$. By the definition of $y_{\min}$, there is an irreducible
representation $\pi_2$ such that
\[
    \pi \hooklongrightarrow \delta\bigl([\num^{y_{\min}}\rho,\num^{\frac{b-1}{2}}\rho]\bigr)\rtimes\pi_2
    \hooklongrightarrow \delta\bigl([\num^{\frac{b\_+1}{2}}\rho, \num^{\frac{b-1}{2}}\rho]\bigr)
    \times \delta\bigl([\num^{y_{\min}}\rho,\num^{\frac{b\_-1}{2}}\rho]\bigr) \rtimes\pi_2 .
\]
Since $\delta([\num^{\frac{b\_+1}{2}}\rho,\num^{\frac{b-1}{2}}\rho])$ is irreducible,
\cite[Lemma~3.2]{Moe-Tadic} yields an irreducible representation $\pi_3$ such that
\[
    \pi\hooklongrightarrow\delta\bigl([\num^{\frac{b\_+1}{2}}\rho,\num^{\frac{b-1}{2}}\rho]\bigr)\rtimes \pi_3 .
\]
By the definition of the $\epsilon$-function \cite[Definition~3]{Kim-Matic}, this means
$\epsilon_\pi((b\_,\rho),(b,\rho))=1$. Then \cite[Lemma~14]{Kim-Matic} gives
\[
    \pi\hooklongrightarrow\delta\bigl([\num^{-\frac{b\_-1}{2}}\rho,\num^{\frac{b-1}{2}}\rho]\bigr)\rtimes\pi_4
\]
for some discrete series representation $\pi_4$, so $-\frac{b\_-1}{2}\in Y$. Since
$b\_>1-2y_{\min}$ means $-\frac{b\_-1}{2}<y_{\min}$, this contradicts the minimality of
$y_{\min}$.

Thus $b\_=1-2y_{\min}\ge1-2y$. It remains to show that
$\epsilon_\pi((b\_,\rho),(b,\rho))=1$. By the definition of $y_{\min}$, there is an irreducible
representation $\pi_2$ such that
$\pi\hookrightarrow\delta([\num^{y_{\min}}\rho,\num^{\frac{b-1}{2}}\rho])\rtimes\pi_2$, where now
$y_{\min}=-\frac{b\_-1}{2}$. Since
\[
    \delta\bigl([\num^{-\frac{b\_-1}{2}}\rho,\num^{\frac{b-1}{2}}\rho]\bigr)\hooklongrightarrow
    \delta\bigl([\num^{\frac{b\_+1}{2}}\rho,\num^{\frac{b-1}{2}}\rho]\bigr)\times
    \delta\bigl([\num^{-\frac{b\_-1}{2}}\rho,\num^{\frac{b\_-1}{2}}\rho]\bigr),
\]
\cite[Lemma~3.2]{Moe-Tadic} again gives an irreducible representation $\pi_3$ with
\[
    \pi\hooklongrightarrow\delta([\num^{\frac{b\_+1}{2}}\rho,\num^{\frac{b-1}{2}}\rho])\rtimes\pi_3.
\]
Hence $\epsilon_\pi((b\_,\rho),(b,\rho))=1$ by \cite[Definition~3]{Kim-Matic}.
\end{proof}

\subsection{Twisted Jordan blocks}

As preparation for the proof of the multiplicity-free restriction result in Theorem~\ref{thm: multipl free}, we study the occurrence of twisted Jordan blocks.

If $\pi$ is a representation of $\GL_n(F)$ and $\chi$ a character of $F^\times$, we write $\chi\otimes\pi$ for $(\chi\circ\det)\otimes\pi$.
Note that for any character $\chi$ and $\delta=\delta\big([\nm{a}\rho,\nm{b}\rho]\big)$,
\[
    \chi \otimes \delta \simeq
    \delta\big([\nm{a} (\chi \otimes \rho),\nm{b}(\chi \otimes \rho)]\big),
\]
since twisting by $\chi\circ\det$ commutes with parabolic induction.

\begin{lemma}\label{lem: twisted Jord}

Let $\pi$ be an irreducible discrete series representation of $\tG_n$ that is not strongly
positive. Then the set of all pairs $(b,\rho_0)\in\Jord(\pi)$ such that the predecessor $b\_$ of
$b$ in $\Jord_{\rho_0}(\pi)$ is defined and $\epsilon_\pi((b\_,\rho_0),(b,\rho_0))=1$ is nonempty.
Let $(a,\rho)$ be an element of it for which $a-a\_$ is minimal.

Suppose that $\chi$ is a unitary character and that
\[
    \mu^*(\pi) \geq
    \delta\Bigl(\bigl[
    \num^{-\frac{a\_-1}{2}}(\chi\otimes\rho),\,
    \num^{\frac{a-1}{2}}(\chi\otimes\rho)
    \bigr]\Bigr)\otimes\tau
\]
for some irreducible representation $\tau$. Then $(a,\chi\otimes\rho)$ and
$(a\_,\chi\otimes\rho)$ belong to $\Jord(\pi)$, $a\_$ is the predecessor of $a$ in
$\Jord_{\chi\otimes\rho}(\pi)$, and
\[
    \epsilon_\pi\bigl((a\_,\chi\otimes\rho),(a,\chi\otimes\rho)\bigr)=1 .
\]
\end{lemma}

\begin{proof}
The set of pairs $(b,\rho_0)\in\Jord(\pi)$ satisfying the conditions in the statement is nonempty by \cite[Proposition~15]{Kim-Matic}.

Put $\rho':=\chi\otimes\rho$ and
\[
    \delta':=\delta\bigl(\bigl[\num^{-\frac{a\_-1}{2}}\rho',\num^{\frac{a-1}{2}}\rho'\bigr]\bigr)
    \cong\chi\otimes\delta\bigl(\bigl[\num^{-\frac{a\_-1}{2}}\rho,\num^{\frac{a-1}{2}}\rho\bigr]\bigr),
\]
a representation of $\GL_{m_0}(F)$, and let $\tM=\GL_{m_0}(F)\times\tG_{n-m_0}$. Note that $\rho'$
is unitary. Since twists of $\rho'$ occur in the cuspidal support of the discrete series $\pi$,
the representation $\rho'$ is essentially self-dual \cite[Proposition~2.5, Remark~2.3]{Kim}.

The Jacquet module $r_{(m_0)}(\pi)$ is an admissible representation of $\tM$ of finite length. Hence its endomorphism algebra is finite-dimensional, and the Bernstein center $\mathfrak Z(\tM)$
acts on it through a finite-dimensional commutative quotient. Therefore $r_{(m_0)}(\pi)$ is the direct sum of its generalized eigenspaces for $\mathfrak Z(\tM)$. These are indexed by cuspidal
supports of $\tM$, i.e.\ cuspidal data up to $\tM$-conjugacy, and every irreducible subquotient of a given summand has the cuspidal support indexing it.

Since $\delta'\otimes\tau$ is an irreducible subquotient of $r_{(m_0)}(\pi)$, the summand $V$ indexed by the cuspidal support of $\delta'\otimes\tau$ is nonzero. Being of finite length, $V$
has an irreducible quotient $\lambda\otimes\pi_0$, with $\lambda\in\operatorname{Irr}(\GL_{m_0}(F))$
and $\pi_0\in\operatorname{Irr}(\tG_{n-m_0})$. As cuspidal supports are taken in $\tM$, the cuspidal support of $\lambda$ equals, as a multiset, that of $\delta'$:
\[
    \operatorname{supp}(\lambda)=\Bigl\{\num^{x}\rho' : x\in\tfrac{a-1}{2}+\mathbb{Z},\
    -\tfrac{a\_-1}{2}\le x\le\tfrac{a-1}{2}\Bigr\}.
\]
Since $\lambda\otimes\pi_0$ is a quotient of $r_{(m_0)}(\pi)$, Frobenius reciprocity gives
$\pi\hookrightarrow\lambda\rtimes\pi_0$.

We claim that $\lambda\cong\delta'$.
By the (subrepresentation version of the) Langlands classification for general linear groups,
$\lambda\hookrightarrow\delta(\Delta_1)\times\cdots\times\delta(\Delta_k)$, where
$\Delta_1,\dots,\Delta_k$ are segments with $e(\Delta_1)\le\cdots\le e(\Delta_k)$ whose union,
with multiplicities, is $\operatorname{supp}(\lambda)$. Since $\operatorname{supp}(\lambda)$ has
no repetitions and forms a single segment, the $\Delta_l$ are pairwise disjoint pieces of
$[\num^{-\frac{a\_-1}{2}}\rho',\num^{\frac{a-1}{2}}\rho']$. Disjoint pieces have distinct
exponents, and the one with the smallest exponent is the lowest piece. Hence
\[
    \Delta_1=\bigl[\num^{-\frac{a\_-1}{2}}\rho',\num^{\frac{b-1}{2}}\rho'\bigr]
\]
for some $b\le a$ with $\frac{b-1}{2}\in\frac{a-1}{2}+\mathbb{Z}$, and $b=a$ if and only if $k=1$.

Suppose $k\ge2$, so that $b\le a-2$. Since
$\pi\hookrightarrow\delta(\Delta_1)\rtimes\bigl(\delta(\Delta_2)\times\cdots\times\delta(\Delta_k)\rtimes\pi_0\bigr)$
and $\delta(\Delta_1)$ is irreducible, \cite[Lemma~3.2]{Moe-Tadic} gives an irreducible
representation $\pi_1$ such that $\pi\hookrightarrow\delta(\Delta_1)\rtimes\pi_1$.
Lemma~\ref{lem: segments 0}, applied with $y=-\frac{a\_-1}{2}\le0$, shows that
$(b,\rho')\in\Jord(\pi)$, that $b\_$ is defined, that $b\_\ge a\_$, and that
$\epsilon_\pi((b\_,\rho'),(b,\rho'))=1$. In particular, $(b,\rho')$ belongs to the set in the
statement of the lemma. But
\[
    b-b\_\le b-a\_<a-a\_,
\]
which contradicts the minimality of $a-a\_$. Hence $k=1$ and $\lambda\cong\delta'$, proving the
claim. Thus,
\[
    \pi \hookrightarrow \delta \bigl(\bigl[\num^{-\frac{a\_-1}{2}}\rho',\num^{\frac{a-1}{2}}\rho'\bigr]\bigr)\rtimes\pi_0.
\]
Applying Lemma~\ref{lem: segments 0} to this embedding with $y=-\frac{a\_-1}{2}$ and $b=a$, we get
$(a,\rho')\in\Jord(\pi)$. Moreover, the predecessor $c$ of $a$ in $\Jord_{\rho'}(\pi)$ is defined,
satisfies $c\ge a\_$, and $\epsilon_\pi((c,\rho'),(a,\rho'))=1$. By the minimality of $a-a\_$ we
have $a-c\ge a-a\_$, i.e.\ $c\le a\_$. Hence $c=a\_$. Thus $(a\_,\rho')\in\Jord(\pi)$, $a\_$ is the
predecessor of $a$ in $\Jord_{\rho'}(\pi)$, and
\[
    \epsilon_\pi\bigl((a\_,\chi\otimes\rho),(a,\chi\otimes\rho)\bigr)=1 .
\]
\end{proof}

\begin{proposition}\label{prop: mu star}
Let $\pi$ be an irreducible discrete series representation of $\tG_n$. If $\pi$ is not supercuspidal, then there exist an irreducible representation $\theta$ of $\GL_m(F)$ and an irreducible discrete series representation $\pi'$ of $\tG_{n-m}$, for some $1\le m\le n$, such that
\begin{enumerate}
    \item[(i)] $\pi$ is a subrepresentation of $\theta\rtimes\pi'$;
    \item[(ii)] the term $\theta\otimes\pi'$ occurs with multiplicity one in $\mu^*(\pi)$;
    \item[(iii)] if $(\chi\otimes\theta)\otimes\tau$ occurs in $\mu^*(\pi)$, where $\chi$ is a unitary character and $\tau$ is an irreducible representation of $\tG_{n-m}$, then $\chi\otimes\theta\cong\theta$ and $\tau\cong\pi'$.
\end{enumerate}
\end{proposition}

\begin{proof}
We distinguish two cases, according to whether $\pi$ is strongly positive.

\medskip
\noindent\textbf{Case 1: $\pi$ is strongly positive.}
By \cite[Theorem~5.3]{Kim}, $\pi$ is the unique irreducible subrepresentation of
\[      
    \delta(\Delta_1)\times\delta(\Delta_2)\times\cdots\times \delta(\Delta_k)\rtimes\pi_{\cusp},
\]
where $\Delta_l=[\num^{a_l}\rho_l,\num^{b_l}\rho_l]$, $l=1,\dots,k$, are strongly positive segments, with $\rho_l$ unitary essentially self-dual cuspidal and $a_l>0$, such that $0<e(\Delta_1)\le\cdots\le e(\Delta_k)$. Since $\pi$ is not supercuspidal, $k\ge1$. Let $j$ be the index such that
\[
    e_0:=e(\Delta_1)=\cdots=e(\Delta_j)<e(\Delta_{j+1}).
\]
Put $\theta:=\delta(\Delta_1)\times\cdots\times\delta(\Delta_j)$. The representation $\theta$ is irreducible because segments with equal exponents are not linked. 
By \cite[Theorem~5.1]{Kim}, the representation
\[
    \delta(\Delta_{j+1})\times\cdots\times\delta(\Delta_k) \rtimes\pi_{\cusp},
\]
contains a unique irreducible subrepresentation  $\pi'$.
Since $\theta\rtimes\pi'$ is a nonzero subrepresentation of
$\theta\times\delta(\Delta_{j+1})\times\cdots\times\delta(\Delta_k)\rtimes\pi_{\cusp}$, any irreducible subrepresentation of $\theta\rtimes\pi'$ is isomorphic to $\pi$. Hence $\pi\hookrightarrow\theta\rtimes\pi'$, proving (i).

By Frobenius reciprocity, $\theta\otimes\pi'$ occurs in $\mu^*(\pi)$.
Furthermore, \cite[Lemma~5.2]{Kim} implies that $\theta\otimes\pi'$ occurs with multiplicity one in $\mu^*(\theta\rtimes\pi')$, and hence also in $\mu^*(\pi)$. This proves (ii).

For (iii), we first describe an arbitrary irreducible constituent $\eta\otimes\tau$ of $\mu^*(\pi)$. As 
$\pi \hookrightarrow \delta(\Delta_1)\times\cdots\times\delta(\Delta_k)\rtimes\pi_{\cusp}$ and $\mu^*(\pi_{\cusp})=1\otimes\pi_{\cusp}$, the structural formula \cite[Theorem~2]{Kim-Matic}, together with the property that $\rho_l$ are essentially self-dual, implies
\[
    \eta\le\prod_{l=1}^{k}\delta([\num^{-i_l}\rho_l,\num^{-a_l}\rho_l])\times\delta([\num^{j_l+1}\rho_l,\num^{b_l}\rho_l])
    \qquad
\]
and
\[    \tau\le\prod_{l=1}^{k}\delta([\num^{i_l+1}\rho_l,\num^{j_l}\rho_l])\rtimes\pi_{\cusp},
\]
for some $a_l-1\le i_l\le j_l\le b_l$. Here $\delta([\num^{x}\rho_l,\num^{y}\rho_l])$ is omitted when $x>y$. 

 If $i_l\ge a_l$ for some $l$, then $\num^{-a_l}\rho_l$, whose exponent is negative, belongs to the cuspidal support of $\eta$, contradicting the positivity of exponents (Lemma~\ref{lem: strong positive}). Hence $i_l=a_l-1$ for all $l$, and
\[
    \eta\le\prod_{l=1}^{k}\delta \bigl([\num^{j_l+1}\rho_l,\num^{b_l}\rho_l]\bigr),
\qquad
    \tau \le \prod_{l=1}^{k} \delta
    \bigl([\num^{a_l}\rho_l,\num^{j_l}\rho_l]\bigr)\rtimes\pi_{\cusp}.
\]
For each $l$ with $j_l<b_l$, the segment $[\num^{j_l+1}\rho_l,\num^{b_l}\rho_l]$ is obtained from $\Delta_l$ by removing its lowest $j_l+1-a_l\ge0$ elements. Hence
\[
    e\bigl([\num^{j_l+1}\rho_l,\num^{b_l}\rho_l]\bigr)=\frac{j_l+1+b_l}{2}
    \ \ge\ \frac{a_l+b_l}{2}=e(\Delta_l)\ \ge\ e_0 .
\]
The first inequality is an equality if and only if $j_l=a_l-1$, and the second if and only if $l\le j$, by the definition of $j$. 

Summing the exponents in the cuspidal support of $\eta$, counted with multiplicity, we obtain
\[
    \sum_{\num^{x}\rho_0\in\operatorname{supp}(\eta)}x
    \ \ge\ e_0\cdot\deg\eta,
\]
where $\deg\eta$ denotes the number of cuspidal representations in $\operatorname{supp}(\eta)$, counted with multiplicity. Equality holds only if every nonempty segment $[\num^{j_l+1}\rho_l,\num^{b_l}\rho_l]$ is equal to $\Delta_{r_l}$ for some $r_l\le j$.

Now, suppose that $\eta=\chi\otimes\theta$ . Since $\chi$ is unitary, the exponents of $\chi\otimes\theta$ are the same as those of $\theta$. Comparing degrees (so that $\deg\eta=\deg\theta$), we obtain $j_l=a_l-1$ for $l\le j$ and $j_l=b_l$ for $l>j$. It follows that
\[
    \chi\otimes\theta
    =\delta(\Delta_{r_1})\times\cdots\times\delta(\Delta_{r_j})
    \cong \delta(\Delta_1)\times\cdots\times\delta(\Delta_j)
    =\theta,
\]
where the equivalence follows from the irreducibility of $\theta$. Thus, $\chi\otimes\theta\cong\theta$, and
\[
    \tau\le\delta(\Delta_{j+1})\times\cdots\times\delta(\Delta_k)
    \rtimes\pi_{\cusp}.
\]

By transitivity of Jacquet modules, every exponent occurring in $\mu^*(\tau)$ also occurs in $\mu^*(\pi)$ and is therefore positive. Applying the preceding argument to $\tau$, we conclude that $\tau$ is strongly positive. Finally, \cite[Theorem~5.3]{Kim} implies that $\pi'$ is the unique strongly positive subquotient of
\[
    \delta(\Delta_{j+1})\times\cdots\times\delta(\Delta_k)
    \rtimes\pi_{\cusp}.
\]
Consequently, $\tau\cong\pi'$. This proves (iii) in Case~1.

\medskip

\noindent\textbf{Case 2: $\pi$ is not strongly positive.}
Choose $(a,\rho)\in\Jord(\pi)$ as in Lemma~\ref{lem: twisted Jord}. That is, $a\_$ is defined, $\epsilon_\pi((a\_,\rho),(a,\rho))=1$, and $a-a\_$ is minimal among all such pairs. Put
\[
    \delta:=\delta\bigl(\bigl[\num^{-\frac{a\_-1}{2}}\rho,\num^{\frac{a-1}{2}}\rho\bigr]\bigr),
\]
a representation of $\GL_{m_0}(F)$. Let $X$ be the set of unitary characters $\chi$ such that $\mu^*(\pi)$ contains an irreducible
constituent of the form $(\chi\otimes\delta)\otimes\Pi$. 
By \cite[Lemma~22(1)]{Kim-Matic} we have $1\in X$. By Lemma~\ref{lem: twisted Jord}, for every $\chi\in X$:
\begin{equation}\label{eq: H}
    \text{$a\_$ is the predecessor of $a$ in $\Jord_{\chi\otimes\rho}(\pi)$, and }
    \epsilon_\pi\bigl((a\_,\chi\otimes\rho),(a,\chi\otimes\rho)\bigr)=1 .
\end{equation}

Note that $\chi\otimes\delta\cong\chi'\otimes\delta$ if and only if $\chi\otimes\rho\cong\chi'\otimes\rho$. Choose $\chi_1=1,\chi_2,\dots,\chi_r\in X$ representing the distinct classes, and put
\[
    \rho_i:=\chi_i\otimes\rho,\qquad \delta_i:=\chi_i\otimes\delta
    =\delta\bigl(\bigl[\num^{-\frac{a\_-1}{2}}\rho_i,\num^{\frac{a-1}{2}}\rho_i\bigr]\bigr).
\]
By Lemma~\ref{lem: twisted Jord}, $(a,\rho_i)\in\Jord(\pi)$, so each $\rho_i$ is unitary and essentially self-dual. 
For $i\neq j$, the representations $\rho_i$ and $\rho_j$ are unitary and non-isomorphic, so $\rho_j\not\cong\num^{y}\rho_i$ for every real $y$. Hence the segments of $\delta_i$ and $\delta_j$ are not linked. Then
\[
    \theta:=\delta_1\times\delta_2\times\cdots\times\delta_r .
\]
is irreducible and independent of the order of the factors.

By \cite[Lemma 14]{Kim-Matic}, there exists a discrete series representation $\pi_1$ such that 
\[
    \pi \hookrightarrow \delta_1 \rtimes\pi_1,
\]
with $\Jord(\pi_1) = \Jord(\pi) \setminus \{ (a,\rho), (a_-,\rho)\} $.
The term $\delta_1 \otimes\pi_1$ occurs in $\mu^*(\pi)$ with multiplicity one. Moreover, if $\delta_1 \otimes \tau \leq \mu^*(\pi)$,
then $\tau \simeq \pi_1$ \cite[Lemma~22(1)]{Kim-Matic}. Finally, 
\cite[Theorem 21]{Kim-Matic} implies
\[
    \epsilon_{\pi_1}\bigl((a\_,\rho_2),(a,\rho_2)\bigr)=1.
\]
We repeat the same procedure with $\pi_1$, and on. After finitely many steps, we obtain a discrete series representation $\pi'$ such that
\[
   \pi\hookrightarrow
   \delta_1\times\delta_2\times\cdots\times\delta_r
   \rtimes\pi' = \theta \rtimes\pi',
\]
where $\delta_1\otimes\delta_2\otimes\cdots\otimes\delta_r \otimes\pi'$
occurs in the appropriate Jacquet module of $\pi$ with multiplicity one. Moreover, if
$\delta_1\otimes\delta_2\otimes\cdots\otimes\delta_r\otimes\tau$
occurs in this Jacquet module, then $\tau\cong\pi'$. This implies (i) and (ii).

For (iii), let $\chi$ be a unitary character, and suppose that $(\chi\otimes\theta)\otimes\tau\le\mu^*(\pi)$ for an irreducible $\tau$. Fix $i\in\{1,\dots,r\}$. Since the factors of $\theta$ commute, $\chi\otimes\theta\cong(\chi\chi_i\otimes\delta)\times\Theta_i$, where $\Theta_i:=\prod_{l\ne i}(\chi\otimes\delta_l)$ is irreducible. Hence $m^*(\chi\otimes\theta)$ contains $(\chi\chi_i\otimes\delta)\otimes\Theta_i$. By transitivity of Jacquet modules, $\mu^*(\pi)$ contains an irreducible constituent of the form $(\chi\chi_i\otimes\delta)\otimes\Pi$, that is, $\chi\chi_i\in X$. Therefore $\chi\otimes\rho_i\cong\rho_{\sigma(i)}$ for some $\sigma(i)\in\{1,\dots,r\}$. The map $i\mapsto\sigma(i)$ is injective, since $\chi\otimes\rho_i\cong\chi\otimes\rho_{i'}$ implies $\rho_i\cong\rho_{i'}$. It is therefore a permutation of $\{1,\dots,r\}$, and
\[
    \chi\otimes\theta\cong(\chi\otimes\delta_1)\times\cdots\times(\chi\otimes\delta_r)
    \cong\delta_{\sigma(1)}\times\cdots\times\delta_{\sigma(r)}\cong\theta .
\]
Consequently $\theta\otimes\tau\le\mu^*(\pi)$, i.e.\ $m(\tau)\ge1$, and (ii) gives $\tau\cong\pi'$. This proves (iii) in Case~2.
\end{proof}

\subsection{Multiplicity-free restriction}

In this subsection, we consider the restriction of discrete series representations of $\GSpin_{2n+1}(F)$ to $\Spin_{2n+1}(F)$.

\begin{theorem}\label{thm: multipl free}
Let $\tG_n=\GSpin_{2n+1}(F)$ and $G_n=\Spin_{2n+1}(F)$.
Let $\pi$ be an irreducible discrete series representation of $\tG_n$, and let
$\pi_{\cusp}\in R(\tG_s)$ be the partial cuspidal support of $\pi$. Assume that the
restriction $\pi_{\cusp}|_{G_s}$ is multiplicity free.
Then the restriction $\pi|_{G_n}$ is also multiplicity free.
\end{theorem}

\begin{proof}
We denote by $H_n$ the subgroup of $\tG_n$ defined as 
\[
    H_n := \nu^{-1}((F^\times)^2).
\]
Assume that $\pi_{\cusp}|_{G_s}$ is multiplicity free. We will prove by induction on $n$ that $\pi|_{H_n}$ is multiplicity free. Proposition~\ref{prop: sigma inequiv} then implies that
$\pi|_{G_n}$ is multiplicity free.

If $\pi$ is supercuspidal, then $\pi=\pi_{\cusp}$ and $n=s$. Since  
$\pi_{\cusp}|_{G_n}$ is multiplicity free and $G_n \subset H_n$, it follows that $\pi|_{H_n}$ is also multiplicity free.

Assume that $\pi$ is not supercuspidal.
Then there exist an irreducible smooth representation $\theta$ of
$\GL_{n-k}(F)$ and an irreducible discrete series representation
$\pi'$ of $\tG_k$, for some $k<n$, satisfying (i)--(iii) of
Proposition~\ref{prop: mu star}.
In particular, by (i), $\pi$ is a subrepresentation of
$\theta\rtimes\pi'$.
Since $\pi$ and $\pi'$ have the same partial cuspidal support,
the induction hypothesis implies that $\pi'|_{H_k}$ is
multiplicity free.

We consider $\theta \otimes \pi'$ as a representation of the standard Levi subgroup
\[
  \tM \cong \GL_{n-k}(F)\times \tG_k
\]
of the standard parabolic subgroup $\tP=\tM\tN$ of $\tG_n$.
Then $H_n \cap \tM$ is the corresponding Levi subgroup of the parabolic subgroup
$H_n\cap\tP=(H_n\cap\tM)\tN$ of $H_n$. It has finite index in $\tM$ and contains
\[
    L_0 := \{ (g,h) \in \tM \mid \det(g)=1 \text{ and } \nu(h) \in (F^\times)^2 \}
    = \SL_{n-k}(F) \times H_k .
\]
By \cite[Theorem 2.1]{Tadic}, $\theta|_{\SL_{n-k}(F)}$ is multiplicity free, and by
the induction hypothesis so is $\pi'|_{H_k}$. Both are semisimple of finite length.
Hence
\[
    (\theta \otimes \pi')|_{L_0}
    =\theta|_{\SL_{n-k}(F)}\otimes \pi'|_{H_k}
\]
is a finite direct sum of pairwise non-isomorphic irreducible representations of
the form $\alpha\otimes\beta$. In particular, it is multiplicity free.
Consequently, the restriction of $\theta \otimes \pi'$ to $H_n \cap \tM \supset L_0$ is multiplicity free.

Set
\[
    L:= \{ (g,h) \in \tM \mid \det(g) \in (F^\times)^2 \text{ and } \nu(h) \in (F^\times)^2 \}.
\]
This is a normal subgroup of finite index in $\tM$, contained in $H_n \cap \tM$.

We also record the compatibility of Jacquet modules with restriction.
The unipotent radical $\tN$ is contained in $\ker\nu\subseteq H_n$, so the parabolic
subgroups $\tP$ of $\tG_n$ and $H_n\cap\tP$ of $H_n$ have the same unipotent radical.
Moreover, the modulus character of $H_n\cap\tP$ is the restriction of that of $\tP$.
Hence, for every smooth representation $\Pi$ of $\tG_n$,
\begin{equation}\label{eq: jacquet restriction}
    r^{H_n}_{H_n\cap\tM}\bigl(\Pi|_{H_n}\bigr)\cong r_{\tM}(\Pi)|_{H_n\cap\tM}.
\end{equation}

We need the following technical statements.

\begin{lemma}\label{lem: technical}
\
\begin{enumerate}
    \item[(a)] If $\sigma\otimes\pi''$ is an irreducible constituent of
    $r_{\tM}(\pi)$ such that $(\sigma\otimes\pi'')|_L$ and $(\theta\otimes\pi')|_L$
    have a common irreducible constituent, then
    $\sigma\otimes\pi''\cong\theta \otimes\pi'$.
    \item[(b)] Every irreducible constituent of $(\theta\otimes\pi')|_{H_n \cap \tM}$
    occurs in $r^{H_n}_{H_n \cap \tM}(\pi|_{H_n})$ with multiplicity exactly one.
\end{enumerate}
\end{lemma}

\begin{proof}
(a) Since $L$ is normal in $\tM$ and the quotient
\[
    \tM/L \cong F^\times/(F^\times)^2 \times  F^\times/(F^\times)^2,
    \qquad (g,h)\mapsto \bigl(\det g,\ \nu(h)\bigr),
\]
is finite and abelian, we can apply Proposition~\ref{prop: GK}.
By Corollary~\ref{cor: GK}, there exists a character $\psi$ of $\tM$, trivial on
$L$, such that
\[
    \sigma\otimes\pi''\cong \psi \otimes (\theta\otimes\pi').
\]
Every such character is of the form
$\psi = (\chi \circ\det ) \otimes (\xi \circ\nu)$, where $\chi$ and $\xi$ are
characters of $F^\times$ with $\chi^2=\xi^2=1$. Thus
\[
    \sigma\cong (\chi\circ\det) \otimes \theta
    \quad \text{and} \quad \pi''\cong (\xi\circ\nu)\otimes \pi'.
\]
Since $\sigma\otimes\pi''$ is a constituent of $r_{\tM}(\pi)$,
Proposition~\ref{prop: mu star}(iii) implies $\sigma \cong\theta$ and
$\pi''\cong\pi'$.

(b) Let $\tau$ be an irreducible constituent of $(\theta\otimes\pi')|_{H_n\cap\tM}$.
The representation $r_{\tM}(\pi)$ has finite length. Each of its irreducible
constituents restricts to a representation of $H_n\cap\tM$ of finite length,
because $H_n\cap\tM$ has finite index in $\tM$. Hence, by
\eqref{eq: jacquet restriction}, the multiplicity of $\tau$ in
$r^{H_n}_{H_n\cap\tM}(\pi|_{H_n})$ equals
\[
    \sum_{\sigma\otimes\pi''}
    m\bigl(\sigma\otimes\pi'',\, r_{\tM}(\pi)\bigr)\cdot
    m\bigl(\tau,\, (\sigma\otimes\pi'')|_{H_n\cap\tM}\bigr),
\]
where the sum runs over the isomorphism classes of irreducible constituents
$\sigma\otimes\pi''$ of $r_{\tM}(\pi)$.
If $\tau$ occurs in $(\sigma\otimes\pi'')|_{H_n\cap\tM}$, then every irreducible
constituent of $\tau|_L$ is a common irreducible constituent of
$(\sigma\otimes\pi'')|_L$ and $(\theta\otimes\pi')|_L$. By (a), this forces
$\sigma\otimes\pi''\cong\theta\otimes\pi'$. Hence only $\theta\otimes\pi'$
contributes to the sum. By Proposition~\ref{prop: mu star}(ii), $\theta \otimes\pi'$
occurs in $r_{\tM}(\pi)$ with multiplicity one. As shown above,
$(\theta \otimes \pi')|_{H_n \cap \tM}$ is multiplicity free, so
$m\bigl(\tau,(\theta\otimes\pi')|_{H_n\cap\tM}\bigr)=1$.
Thus the multiplicity of $\tau$ in $r^{H_n}_{H_n\cap\tM}(\pi|_{H_n})$ is exactly one.
\end{proof}

We continue the proof of Theorem~\ref{thm: multipl free}.
Take an irreducible component $\sigma$ of $\pi|_{H_n}$, and let $m(\sigma)$ be the
multiplicity of $\sigma$ in the semisimple representation $\pi|_{H_n}$.
By Lemma~\ref{lem: nu M open}, we have $\tG_n=G_n \tM = H_n\tP$.
Therefore, as in \cite[Proposition 4.1]{Ban-Jantzen}, we have the following
isomorphism of $H_n$-modules:
\[
    \bigl(\theta\rtimes\pi'\bigr)\big|_{H_n}
    =\bigl(i^{\tG_n}_{\tM}(\theta \otimes \pi')\bigr)\big|_{H_n}
    \simeq i^{H_n}_{H_n \cap \tM} \bigl((\theta \otimes \pi')|_{H_n \cap \tM}\bigr)
    =\bigoplus_{j} i^{H_n}_{H_n \cap \tM}(\tau_j),
\]
where $(\theta \otimes \pi')|_{H_n \cap \tM}=\bigoplus_j\tau_j$ is the decomposition into irreducible components. Since $\sigma\hookrightarrow\pi|_{H_n}\hookrightarrow(\theta\rtimes\pi')|_{H_n}$ and $\sigma$ is irreducible, some projection onto a summand is nonzero, hence injective on $\sigma$. Thus there exists an irreducible component $\tau$ of $(\theta \otimes \pi')|_{H_n \cap \tM}$ such that $\sigma$ is a subrepresentation of $i^{H_n}_{H_n \cap \tM}(\tau)$. Frobenius reciprocity gives
\[
    \Hom_{H_n \cap \tM}\bigl(r_{H_n \cap \tM}^{H_n}(\sigma),\tau\bigr)
    \;\simeq\; \Hom_{H_n}\bigl(\sigma, i_{H_n \cap \tM}^{H_n}(\tau)\bigr)\neq 0,
\]
so $\tau$ is a quotient, and in particular a constituent, of
$r_{H_n \cap \tM}^{H_n}(\sigma)$.

Since $\sigma$ occurs in $\pi|_{H_n}$ with multiplicity $m(\sigma)$ and the Jacquet functor is exact, $\tau$ occurs in $r^{H_n}_{H_n\cap\tM}(\pi|_{H_n})$ with multiplicity at least $m(\sigma)$. On the other hand, $\tau$ is an irreducible constituent of $(\theta\otimes\pi')|_{H_n\cap\tM}$. So, by Lemma~\ref{lem: technical}(b), it occurs in $r^{H_n}_{H_n\cap\tM}(\pi|_{H_n})$ with multiplicity exactly one. It follows that $m(\sigma)=1$. This shows that $\pi|_{H_n}$ is multiplicity free, completing the proof.
\end{proof}

\section*{Acknowledgements}

This research was supported in part by the Croatian Science Foundation through project HRZZ-IP-2022-10-4615 and by the Simons Foundation, Travel Support for Mathematicians (MPS-TSM).

\bibliographystyle{amsalpha}
\bibliography{Reference}

\end{document}